\documentclass[11pt,a4paper]{amsart}
\usepackage[T1]{fontenc}
\usepackage{lmodern}
\usepackage{amsmath,amssymb,mathtools}
\usepackage[hmargin=28.45mm,top=30mm,bottom=30mm,headsep=17pt]{geometry}
\usepackage{microtype}
\usepackage{xcolor}
\usepackage[colorlinks=true,linkcolor=blue!45!black,citecolor=blue!45!black,urlcolor=blue!45!black]{hyperref}
\usepackage{enumitem}
\hypersetup{pdftitle={Von Neumann--Day type theorems for C*-algebras with the local lifting property},
 pdfauthor={Jean Roydor}}
\newtheorem{thmcb}{Theorem}

\newtheorem{thmmb}{Theorem}

\newtheorem{mainthm}{Theorem}
\newtheorem{maincor}[mainthm]{Corollary}

\newtheorem{primedcor}{Corollary}

\newtheorem{lem}{Lemma}[section]
\newtheorem{prop}[lem]{Proposition}
\newtheorem{thm}[lem]{Theorem}
\newtheorem{cor}[lem]{Corollary}
\theoremstyle{remark}
\newtheorem{remark}{Remark}
\numberwithin{equation}{section}
\setlist[enumerate]{label=\textup{(\roman*)},leftmargin=*,itemsep=3pt}
\newcommand{\F}{\mathbb F}
\newcommand{\B}{\mathbb B}
\newcommand{\CC}{\mathbb C}
\newcommand{\U}{\mathcal U}

\newcommand{\id}{\mathrm{id}}
\newcommand{\cb}{\mathrm{cb}}
\newcommand{\mb}{\mathrm{mb}}
\newcommand{\loc}{\mathrm{loc}}
\newcommand{\lemb}[1]{\overset{\scriptscriptstyle\loc}{\hookrightarrow}_{#1}}
\newcommand{\lequiv}[1]{\overset{\scriptscriptstyle\loc}{\sim}_{#1}}
\newcommand{\mn}{\otimes_{\min}}
\newcommand{\mx}{\otimes_{\max}}
\newcommand{\vN}{\mathbin{\overline\otimes}}
\newcommand{\av}{\mathop{\mathbb E}\nolimits}
\newcommand{\eps}{\varepsilon}

\DeclareMathOperator{\tr}{tr}
\DeclareMathOperator{\Ad}{Ad}
\DeclareMathOperator{\spn}{span}
\DeclareMathOperator{\Ree}{Re}
\newcommand{\proofanchor}[1]{\raisebox{\normalbaselineskip}[0pt][0pt]{\hypertarget{#1}{}}}
\newcommand{\arxiv}[1]{\mbox{arXiv:\href{https://arxiv.org/abs/#1}{#1}}}
\makeatletter
\newcommand{\linkedbibitem}[2]{%
  \let\savedbiblabel\@biblabel
  \def\@biblabel##1{[\href{#2}{##1}]}%
  \bibitem{#1}%
  \let\@biblabel\savedbiblabel
  \ignorespaces}
\makeatother
\title[Von Neumann--Day type theorems for $C^*$-algebras with the LLP]{Von Neumann--Day type theorems for $C^*$-algebras
with~the local lifting property}
\author{Jean Roydor}
\address{Institut de Math\'ematiques de Jussieu--Paris Rive Gauche, Sorbonne Universit\'e}
\email{jroydor@imj-prg.fr}
\date{}

\begin{document}
\begin{abstract}
We prove a dichotomy for separable unital $C^*$-algebras with the local
lifting property (LLP). Each is either nuclear or locally equivalent to
$C^*(\F_\infty)$ as an operator space. Under the lifting property (LP), the local
equivalence in the nonnuclear case holds in the maximally bounded sense.
Along the way, we show that every exact $C^*$-algebra with the LLP is nuclear,
answering a question of Kirchberg. We also show that the Calkin algebra
detects nuclearity, answering a question of Brown and Ozawa.
Any separable unital nonnuclear $C^*$-algebra with the LP
can replace $C^*(\F_\infty)$ in Kirchberg's criterion for the weak expectation
property (WEP). For separable unital $C^*$-algebras $A,B$ and any
$C^*$-norm $\alpha$ on $A\odot B$,
we prove that $A\otimes_\alpha B$ has the LLP if and only if one factor is nuclear
and the other has the LLP. The analogous criterion holds for the LP.
As an application, we show that the full $C^*$-algebra of Thompson's group $F$ fails the LLP.
We also prove that the maximal tensor product of two nonnuclear von Neumann
algebras detects nuclearity and fails the WEP. In particular,
$\B(\ell_2)\mx\B(\ell_2)$ fails the WEP, answering a question of Pisier.
None of these results relies on a solution to Connes'~embedding~problem.
\end{abstract}
\maketitle

\section{Introduction and main results}

The local lifting property (LLP), introduced by Kirchberg \cite{K}, and
the lifting property (LP) have attracted considerable attention because of their connections
with the weak expectation property (WEP) and Connes'~embedding~problem.
For background and notation, see Pisier's books \cite{PBook,PIOS}.
Since separable nuclear $C^*$-algebras have the LP and have been extensively studied,
it is natural to focus on nonnuclear $C^*$-algebras with the LLP.
Several examples are known (see, e.g., \cite[Corollary~3.8 and Proposition~3.9]{Courtney},
\cite[Corollary~8.5]{ES}, \mbox{\cite[Example~2.16]{OLift}} and \cite[Corollary~0.3]{PJOT}).
A remarkable example is due to Pisier \cite{PFirst}, who constructed
the first nonnuclear $C^*$-algebra with both the LLP and the WEP.

Our initial aim was to prove two new general structural results for
$C^*$-algebras with the LLP (to our knowledge, neither had previously
been formulated as an open question). We were guided by two intuitions.
The first was inspired by the von Neumann--Day problem, which asked
whether every nonamenable group contains a nonabelian free subgroup.
We expected every nonnuclear $C^*$-algebra with the LLP to contain,
in a suitable sense, a~copy of~$C^*(\F_\infty)$. Our second intuition
was that requiring $A\mx A$ to have the LLP should impose strong
restrictions on the structure of $A$ itself.
The proofs of both structural results rely on a new characterization
of nonnuclearity established in Section~\ref{sec:transfer}.

Theorems~\ref{thm:Acb} and~\ref{thm:Amb} below give precise formulations of the first
intuition, while \mbox{Theorem~\ref{thm:tensor}} confirms the second in greater generality,
allowing two different factors and arbitrary \mbox{$C^*$-tensor} norms. In pursuing
these two ideas, we also answered several important open questions about
the LLP, the LP and the WEP.

Let us begin with the first intuition. The full group $C^*$-algebra
$C^*(\F_\infty)$, the prototypical nonexact $C^*$-algebra with the LLP,
is a natural candidate for the role of $\F_2$. It remains to guess
the right notion of containment.

For operator spaces $E,F$, write $E\lemb{\cb}F$ if, for every
finite-dimensional $E_0\subset E$ and every $\eps>0$, there is a linear
embedding $v:E_0\to F$ with $\|v\|_{\cb}\|v^{-1}:v(E_0)\to E_0\|_{\cb}<1+\eps$.
We write $E\lequiv{\cb}F$ if $E\lemb{\cb}F$ and $F\lemb{\cb}E$ hold.
Our first structural result is the following.

\begin{thmcb}\label{thm:Acb}
Let $A$ be a separable unital $C^*$-algebra with the LLP.
Denote by $j:C^*(\F_\infty)\to\B(\ell_2)$ any faithful unital representation.
The following are equivalent.
\begin{enumerate}
\item $A$ is nonnuclear.
\item $A$ is nonexact.
\item $C^*(\F_\infty)\lemb{\cb}A$.
\item There are u.c.p.\ maps $C^*(\F_\infty)\xrightarrow{f_n}A\xrightarrow{g_n}\B(\ell_2)$
such that $g_nf_n\to j$ in the \mbox{point-norm topology}.
\end{enumerate}
\end{thmcb}



For the LP, we need to change categories and consider maximally bounded maps.
Let $E\subset A$ and $F\subset B$ be
closed subspaces of $C^*$-algebras. We write $C^*(\F_\infty)\mx E$ for the closure
of $C^*(\F_\infty)\odot E$ in $C^*(\F_\infty)\mx A$, and similarly for $F\subset B$.
Following \cite{PL} and \cite[Section~2]{PR}, a linear map $v:E\to F$
is \emph{maximally bounded} if
\[
 \|v\|_{\mb}
 =\big\|\id_{C^*(\F_\infty)}\otimes v:C^*(\F_\infty)\mx E\longrightarrow C^*(\F_\infty)\mx F\big\|<\infty.
\]
Replacing $\max$ by $\min$ gives $\|v\|_{\cb}$ \cite[(1.2)]{PR}.
The mb-norm may depend on the ambient $C^*$-algebras $A$ and $B$. With these fixed, we define
$E\lemb{\mb}F$ and $E\lequiv{\mb}F$ as above, using the mb-norm in place
of the cb-norm.

\begin{thmmb}\label{thm:Amb}
Let $A$ be a separable unital $C^*$-algebra with the LP. The following are equivalent.
\begin{enumerate}
\item $A$ is nonnuclear.
\item $A$ is nonexact.
\item $C^*(\F_\infty)\lemb{\mb}A$.
\item There are u.c.p.\ maps $C^*(\F_\infty)\xrightarrow{f_n}A\xrightarrow{g_n}C^*(\F_\infty)$
such that $g_nf_n\to \id_{C^*(\F_\infty)}$ in the \mbox{point-norm topology}.
\end{enumerate}
\end{thmmb}

Recall that a separable $C^*$-algebra $A$ has the LP if and only if
$A\lemb{\mb}C^*(\F_\infty)$ \cite[Theorem~5.4]{PR}. Since every separable
$C^*$-algebra $A$ with the LLP satisfies $A\lemb{\cb}C^*(\F_\infty)$,
we immediately obtain the following corollary from
Theorems~\ref{thm:Acb} and~\ref{thm:Amb}.

\setcounter{mainthm}{1} 
\begin{primedcor}\label{cor:local}
Let $A$ be a separable unital $C^*$-algebra.
\begin{enumerate}[label=\textup{\alph*.}]
\item If $A$ is nonnuclear and has the LLP, then $A\lequiv{\cb}C^*(\F_\infty)$.
\item $A$ is nonnuclear and has the LP if and only if $A\lequiv{\mb}C^*(\F_\infty)$.
\end{enumerate}
\end{primedcor}

Ozawa \cite[Section~8]{O} observed that every nonnuclear $C^*$-algebra with
the LLP known at the time was equivalent to $C^*(\F_\infty)$ in the sense
that each was a c.p.\ complemented subquotient of the other.
But this notion of equivalence is too restrictive for a general result of this kind.
Indeed, Pisier \cite{PFirst} later constructed a nonnuclear $C^*$-algebra $A$
with both the LLP and the WEP.
Every c.p.\ complemented subalgebra of a quotient of $A$
is QWEP, i.e., a quotient of a $C^*$-algebra with the WEP
\cite[Proposition~4.1(ii)]{O}, whereas $C^*(\F_\infty)$ is not
(see \cite{JNVWY} and \cite[Theorem~1.1 and Proposition~3.19]{O}).
Yet Pisier \cite[Remark~7.5]{PFirst} showed that $A$ is locally equivalent
to $C^*(\F_\infty)$ as an operator space.
By part~\textup{a.}~of Corollary~\ref{cor:local}, this local equivalence is
automatic for every separable unital nonnuclear $C^*$-algebra with the LLP.

A surprising difference between the LP and the LLP emerges here.
Part~\textup{b.}~gives an equivalence for the LP, whereas
part~\textup{a.}~gives only one implication for the LLP.
As we show in Remark~\ref{rem:counterexample}, the converse of
part~\textup{a.}~fails even when there are unital complete isometries
in both directions.

Before completing the proofs of Theorems~\ref{thm:Acb} and~\ref{thm:Amb},
we deduce Theorems~\ref{thm:exact} and~\ref{thm:wep} directly from
Proposition~\ref{prop:stable}.

Theorem~\ref{thm:exact} answers Kirchberg's question of whether a nonnuclear
$C^*$-algebra with the LLP can be exact (see Ozawa \cite[Section~8]{O}).

\begin{mainthm}\label{thm:exact}
Every exact $C^*$-algebra with the LLP is nuclear.
\end{mainthm}

Let $\mathcal Q=\B(\ell_2)/\mathcal K(\ell_2)$ be the Calkin algebra.
Ozawa \cite[Section~8]{O} observed that the two tensor norms coincide on
$A\odot\mathcal Q$ if and only if $A$ is exact and has the LLP
(see also \cite[Proposition~4.1]{Pop}). By Theorem~\ref{thm:exact},
$\mathcal Q$ thus detects nuclearity, answering a question of Brown and Ozawa
\cite[Problem~10.4.1]{BO}. For every $C^*$-algebra $A$,
\[
 A\mn\mathcal Q=A\mx\mathcal Q
 \quad\Longleftrightarrow\quad A\text{ is nuclear}.
\]

A different proof of this criterion, and hence of Theorem~\ref{thm:exact},
was recently given in \cite[Theorem~1]{Aw}.

Let $G$ be a discrete group. By \cite[Theorem~A]{RLE}, $G$ is exact if and only if
$C_r^*(G)\lemb{\cb}C^*(\F_\infty)$. If $C_r^*(G)$ has the LLP, it admits
such a local embedding and is therefore exact, hence nuclear by
\mbox{Theorem~\ref{thm:exact}}. Together with Lance's theorem~\cite[Theorem~4.2]{Lance}
(see also Pisier~\cite[Corollary~9.29]{PBook}), this gives
\[
 C_r^*(G)\text{ has the LLP}
 \quad\Longleftrightarrow\quad G\text{ is amenable}
 \quad\Longleftrightarrow\quad C_r^*(G)\text{ has the WEP}.
\]


Theorem~\ref{thm:wep} concerns the role of $C^*(\F_\infty)$ in Kirchberg's
characterization of the WEP. Recall that, by Kirchberg's criterion
\cite[Corollary~3.17(iii)]{O}, a $C^*$-algebra $A$ has the WEP if and only if
$C^*(\F_\infty)\mn A=C^*(\F_\infty)\mx A$
(see Pisier~\cite[pp.~330--332]{PJOT} for an elegant~proof).
In view of the local equivalence established in
part~\textup{b.}~of Corollary~\ref{cor:local}, it is natural to ask whether
any separable unital nonnuclear $C^*$-algebra with the LP can replace
$C^*(\F_\infty)$ in this criterion.

\begin{mainthm}\label{thm:wep}
Let $L$ be a separable unital nonnuclear $C^*$-algebra with the LP.
For every $C^*$-algebra $A$, the following are equivalent.
\begin{enumerate}
\item $A$ has the WEP.
\item $L\mn A=L\mx A$.
\end{enumerate}
\end{mainthm}

By Theorem~\ref{thm:wep} and Kirchberg's criterion \cite[Corollary~3.17(iii)]{O},
a separable unital nonnuclear $C^*$-algebra with the LP has the WEP if and only
if $C^*(\F_\infty)$ does. Now the negative solution of Connes' embedding problem
\cite{JNVWY} implies that $C^*(\F_\infty)$ fails the WEP
\cite[Theorem~1.1 and Proposition~3.19]{O}. Thus, for every separable $C^*$-algebra $A$,
\begingroup
\spaceskip=.24em
\thickmuskip=3mu
\medmuskip=2mu
\[
 A\text{ is nuclear}
 \Longleftrightarrow
 A\text{ has the LP and the WEP}
 \Longleftrightarrow
 A\mn\ell_\infty(C^*(\F_\infty))=A\mx\ell_\infty(C^*(\F_\infty)).
\]
\endgroup
Indeed, nuclearity implies the WEP and, by Choi--Effros \cite{CL}, the LP.
For the converse, we may pass to the unitization.
The second equivalence is due to Pisier \cite[Proposition~2.5 and its proof]{PGL}.
As a consequence, all of Pisier's examples of nonnuclear $C^*$-algebras
with the WEP and the LLP fail the LP.

We now turn to our second set of structural results, which concern tensor products.
The failure of the LLP for
$C^*(\F_2\times\F_2)=C^*(\F_2)\mx C^*(\F_2)$, recently proved in \cite{Ioana,Ma,RM},
shows that two algebras with the LP can have a maximal tensor product
without the LLP. The next result characterizes exactly when a tensor product
of $C^*$-algebras has the LP or the LLP.

\begin{mainthm}\label{thm:tensor}
Let $A$ and $B$ be separable unital $C^*$-algebras.
For every $C^*$-norm $\alpha$ on $A\odot B$, the following are equivalent.
\begin{enumerate}
\item $A\otimes_\alpha B$ has the LLP (respectively the LP).
\item One factor is nuclear and the other has the LLP (respectively the LP).
\end{enumerate}
\end{mainthm}

In particular, for every separable unital $C^*$-algebra $A$ and every
$C^*$-norm $\alpha$ on $A\odot A$,
\[
 A\otimes_\alpha A\text{ has the LLP}
 \quad\Longleftrightarrow\quad A\text{ is nuclear}
 \quad\Longleftrightarrow\quad A\otimes_\alpha A\text{ has the LP}.
\]

Combining Th.~\ref{thm:Acb}, Th.~\ref{thm:Amb} and Th.~\ref{thm:tensor},
we obtain immediately the following corollary.

\begin{primedcor}\label{cor:joint}
Let $A$ and $B$ be separable unital $C^*$-algebras and let $\alpha$ be a
$C^*$-norm on $A\odot B$.
\begin{enumerate}[label=\textup{\alph*.}]
\item If $A$ and $B$ have the LLP, then $A\otimes_\alpha B$ fails the LLP if and only if
$C^*(\F_\infty)\lemb{\cb}A$ and $C^*(\F_\infty)\lemb{\cb}B$.
\item If $A$ and $B$ have the LP, then $A\otimes_\alpha B$ fails the LP
(equivalently, the LLP) if and only if
$C^*(\F_\infty)\lemb{\mb}A$ and $C^*(\F_\infty)\lemb{\mb}B$.
\end{enumerate}
\end{primedcor}

Theorem~\ref{thm:tensor} allows us to extend the failure of the LLP for
$C^*(\F_2\times\F_2)$ to direct products of arbitrary countable nonamenable groups.
This extension is particularly relevant to Thompson's group $F$, which contains
a copy of $F\times F$ but no nonabelian free subgroup~\cite[Theorem~3.1]{BS}. OpenAI~\cite[Theorem~1.1]{ThompsonF}
proved that $F$ is nonamenable (see~\cite[Theorem~0.1]{KL}
for a simplified proof).

\begin{maincor}\label{cor:groups}
Let $G$ be a countable discrete group containing a direct product of two
nonamenable groups. Then $C^*(G)$ fails the LLP.
In particular, this holds for Thompson's groups $F,T$ and $V$.
\end{maincor}

Ozawa \cite[Theorem~1]{OExp} proved that $\B(\ell_2)\mn\B(\ell_2)$ fails
the WEP. Pisier \cite[Chapter~25, Problem~8]{PBook} asked whether the same
holds for the maximal tensor product. We obtain an affirmative answer
as a consequence of a new test for nuclearity.

\begin{mainthm}\label{thm:nuctest}
Let $M$ and $N$ be unital $C^*$-algebras, each containing a unital
completely isometric copy of $\B(\ell_2)$.
For every $C^*$-algebra $A$, the following are equivalent.
\begin{enumerate}
\item $A$ is nuclear.
\item $A\mn(M\mx N)=A\mx(M\mx N)$.
\end{enumerate}
Consequently, $M\mx N$ fails the WEP.
In particular, $\B(\ell_2)\mx\B(\ell_2)$ fails the WEP.
\end{mainthm}

By Wassermann's theorem \cite[Corollary~1.9]{W} (see also \cite[p.~434]{OP}),
every nonnuclear von Neumann algebra contains a $C^*$-subalgebra
isomorphic to $\ell_\infty(\{\mathbb M_n\}_{n\ge1})$.
We may assume that the embedding $\iota$ is unital (if necessary, replace it by
$x=(x_n)\mapsto\iota(x)+x_1(1-\iota(1))$).
Thus Theorem~\ref{thm:nuctest} applies with $M$ and $N$ two nonnuclear von Neumann algebras.

\subsection*{Outline of the proofs}
In both Theorems~\ref{thm:Acb} and~\ref{thm:Amb}, we prove
\mbox{(i) $\Rightarrow$ (iv)} in two steps.
We first obtain the approximate u.c.p.\ factorizations required in (iv) with $A$ replaced by matrix
algebras $\mathbb M_k(A)$, where $k$ may vary. We then show how to remove the
matrix amplification. The estimates obtained in the first step already suffice
to prove Theorems~\ref{thm:exact}~and~\ref{thm:wep}.

In Section~\ref{sec:transfer} we characterize nonnuclearity without any lifting
assumption. We generalize the diagonal argument in the proof of Lance's theorem
(Lemma~\ref{lem:diagonal}) and establish a converse (Proposition~\ref{prop:diagonal})
via the Bernoulli cocycle construction of Berendschot and Vaes~\cite{BV},
as adapted in~\cite[Proposition~3.4]{RU}.
Using a compression argument based on finite quotients of the wreath product
$\Gamma$ (Lemma~\ref{lem:compression}), we obtain a characterization of nonnuclearity
in terms of maximal tensor norms (Proposition~\ref{prop:transfer}). The key point
is that the matrix sizes and the homomorphism $\varphi$ can be chosen independently
of the coefficient algebras. In Section~\ref{sec:matrix} we exploit this uniformity
to obtain almost completely isometric embeddings of finite-dimensional spans of
words in $C^*(\F_\infty)$ into matrix algebras over $A$ under the LLP, and their
$\mb$-counterparts under the LP (Proposition~\ref{prop:stable}).
These embeddings yield Theorems~\ref{thm:exact} and~\ref{thm:wep}.
They also give the approximate factorizations mentioned above, first on the
free generators (Corollary~\ref{cor:targets}) and then on all of $C^*(\F_\infty)$
by Remark~\ref{rem:generators}.

A two-factor version of Proposition~\ref{prop:transfer} plays a central role in
Section~\ref{sec:tensor}. The crucial observation is that the lower bound for
the maximal tensor norm survives passage to the minimal tensor product of the
two factors (Corollary~\ref{cor:two}). This allows us to reduce the necessity of
a nuclear factor in Theorem~\ref{thm:tensor} to the failure of the LLP for
\mbox{$C^*(\F_2\times\F_2)$} (Lemma~\ref{lem:obstruction}).
Corollary~\ref{cor:groups} follows from Theorem~\ref{thm:tensor} and the
existence of conditional expectations onto subgroup $C^*$-algebras.
To prove Theorem~\ref{thm:nuctest}, we use Pisier's separable unital nonnuclear
$C^*$-algebra $\mathcal A$ with both the WEP and the LLP \cite[Theorem~4.8]{PW}.
After reducing to the case where $A$ is separable and unital and $M=N=\B(\ell_2)$,
we show that condition~(ii)~of~Theorem~\ref{thm:nuctest} implies that
$A\mn\mathcal A$ has the LLP.
Theorem~\ref{thm:tensor} then forces $A$ to be nuclear.

Returning to Theorems~\ref{thm:Acb} and~\ref{thm:Amb}, we can already prove
\mbox{(i) $\Rightarrow$ (iv)} when $A$ is properly infinite, since in this
case we may take $k=1$ in Corollary~\ref{cor:targets} (see Remark~\ref{rem:properly-infinite}).
Section~\ref{sec:remove} is devoted to the deamplification step
(Theorem~\ref{cancel}), which holds for an arbitrary unital $C^*$-algebra $A$.
For each approximation we use a single quantum expander of fixed degree,
whose dimension is chosen after the matrix size $k$ is known.
Its spectral gap yields an operator inequality for a Choi matrix.
We then combine uniform majorization with a minimax argument to approximate
the prescribed unitaries simultaneously through a single corner isomorphic to $A$.
In Section~\ref{sec:end} we combine Corollary~\ref{cor:targets} with
Theorem~\ref{cancel} to complete the proofs of Theorems~\ref{thm:Acb} and~\ref{thm:Amb}.

We emphasize that our proofs use no ingredients from any of the known
negative solutions to Connes' embedding problem. We invoke the negative
answer itself \cite{JNVWY} only in the observations following
Corollary~\ref{cor:local} and Theorem~\ref{thm:wep} above.

\section{A characterization of nonnuclearity}\label{sec:transfer}

\subsection{The diagonal argument and Bernoulli cocycles}

For a unital $C^*$-algebra $A$
and a discrete group $\Gamma$, recall that the normal tensor norm of Effros
and Lance is given by
$\|z\|_{\mathrm{nor}}=\sup_{\rho,R}\|(\rho\cdot R)(z)\|$ for $z\in A\odot L(\Gamma)$
(see Pisier~\cite{PL}). Here $\rho:A\to\B(H)$ and $R:L(\Gamma)\to\B(H)$
range over commuting unital representations with $R$ normal, and
$(\rho\cdot R)(a\otimes x)=\rho(a)R(x)$.

For a discrete group $G$ with identity $e$, write $u_g$ for the canonical
unitaries of $C^*(G)$ and $\lambda_g=\lambda_G(u_g)$ for their images under
the left regular representation on $\ell_2(G)$.
Let $\upsilon:\Gamma\to G$ be a surjective homomorphism.
We say that a unital $*$-homomorphism $\Upsilon:C^*(G)\to A\otimes_{\mathrm{nor}}L(\Gamma)$ is
\emph{$\upsilon$-graded} if
\begin{equation}\label{eq:diagonal}
 \Upsilon_g:=\Upsilon(u_g)=\sum_{t\in\upsilon^{-1}(g)}a_{g,t}\otimes\lambda_t
 \qquad(g\in G)
\end{equation}
with finite sums and $a_{g,t}\in A$.

\begin{lem}\label{lem:diagonal}
If $A$ is nuclear, every $\upsilon$-graded unital $*$-homomorphism
$\Upsilon:C^*(G)\to {A\otimes_{\mathrm{nor}}L(\Gamma)}$ factors through $C_r^*(G)$.
\end{lem}

\begin{proof}
Represent $A$ faithfully and unitally on a Hilbert space $K$.
Write $K\otimes\ell_2(\Gamma)=\bigoplus_{h\in G}K_h$, where
$K_h=K\otimes\ell_2(\upsilon^{-1}(h))$. By \eqref{eq:diagonal}, $\Upsilon_g K_h=K_{gh}$.
The unitary
\[
 U:\ell_2(G)\otimes K_e\longrightarrow K\otimes\ell_2(\Gamma),\qquad
 U(\delta_h\otimes\zeta)=\Upsilon_h\zeta\quad(\zeta\in K_e)
\]
satisfies $U^*\Upsilon_g U=\lambda_g\otimes1_{K_e}$. Since $A$ is nuclear, the normal
and minimal tensor norms agree on $A\odot L(\Gamma)$. Thus
$\|\Upsilon(x)\|_{\mathrm{nor}}\le\|\lambda_G(x)\|$ for every $x\in C^*(G)$.
\end{proof}

\begin{remark}\label{rem:lance}
To recover the implication from nuclearity of $C_r^*(G)$ to amenability of $G$
in Lance's theorem \cite[Theorem~4.2]{Lance}, take $A=C_r^*(G)$, $\Gamma=G$,
$\upsilon=\id_G$ and $\Upsilon_g=\lambda_g\otimes\lambda_g$. On $\ell_2(G)$, the identity
representation $\rho$ of $A$ commutes with the normal representation $R$ of
$L(G)$ given by $R(\lambda_g)=r_g=J\lambda_gJ^*$, where
$r_g\delta_h=\delta_{hg^{-1}}$ and $J$ is the unitary defined by
$J\delta_h=\delta_{h^{-1}}$.
Let $\eps:C^*(G)\to\CC$ denote the trivial character. Since
$(\rho\cdot R)(\Upsilon_g)=\lambda_g r_g$ fixes $\delta_e$ for every $g\in G$,
if $C_r^*(G)$ is nuclear, Lemma~\ref{lem:diagonal} gives
\[
 |\eps(x)|
 =\big|\langle(\rho\cdot R)(\Upsilon(x))\delta_e,\delta_e\rangle\big|
 \leq\|\Upsilon(x)\|_{\mathrm{nor}}
 \leq\|\lambda_G(x)\|
\]
for every $x\in C^*(G)$. Thus $\eps$ factors through $C_r^*(G)$, and hence $G$ is amenable.
\end{remark}

For the converse to Lemma~\ref{lem:diagonal}, a single pair of groups
$G$ and $\Gamma$ works for all separable unital $C^*$-algebras $A$.
We take $G=\F_\infty$ and, following
\cite[Proposition~3.4]{RU}, replace the first copy of $\lambda_s$ in
$\lambda_s\otimes\lambda_s$ by a unitary in $A$ depending on a Bernoulli
variable. To accommodate both this variable and the shift, we use the wreath product
\[
 \Gamma=\Delta\wr\F_\infty=N\rtimes\F_\infty,\qquad
 \Delta=\bigoplus_{j\ge1}\mathbb Z/2\mathbb Z,\qquad
 N=\bigoplus_{\F_\infty}\Delta,
\]
where $\F_\infty$ acts on $N$ by the left shift. We fix this group and
the canonical projection $\upsilon:\Gamma\to\F_\infty$, $\upsilon(f,g)=g$,
for the rest of this section.
With Haar probability $\mu$, the dual
$X=\widehat N=(\widehat\Delta)^{\F_\infty}$ is a Bernoulli space with
standard nonatomic base $\widehat\Delta$. Fourier transform identifies
\[
 L^\infty(X,\mu)=L(N),\qquad
 L^\infty(X,\mu)\rtimes\F_\infty=L(\Gamma).
\]
Thus $N=\ker\upsilon$ encodes the Bernoulli variable and
$v_g=\lambda_{(0,g)}\in L(\Gamma)$ implements the shift by $g$.

We identify each group algebra $\CC[G]$ with the span of the $\lambda_g$ in $L(G)$.
For each free generator $s$ of $\F_\infty$, choose a unitary
$w_s\in A\odot\CC[N]$, viewed as a function of finitely many Bernoulli
coordinates with values in the unitary group $\U(A)$ of $A$.
By freeness, $\Upsilon_s=(1\otimes v_s)w_s$ defines
a unital $*$-homomorphism $\Upsilon:C^*(\F_\infty)\to A\otimes_{\mathrm{nor}}L(\Gamma)$. Since $N=\ker\upsilon$,
taking products and adjoints gives \eqref{eq:diagonal} for every $g$.
Conversely, every $\upsilon$-graded $\Upsilon$ arises this way, with
$w_s=(1\otimes v_s^*)\Upsilon_s$.

For a finite subset $F$ of a discrete group $G$, put
$E_F=\spn\{u_g:g\in F\}\subset C^*(G)$.

\begin{prop}\label{prop:diagonal}
Let $A$ be a separable unital $C^*$-algebra. The following are equivalent.
\begin{enumerate}
\item $A$ is nonnuclear.
\item For every finite $F\subset\F_\infty$ and every $\eps>0$, there exists
a $\upsilon$-graded unital $*$-homomorphism
$\Upsilon:C^*(\F_\infty)\to A\otimes_{\mathrm{nor}}L(\Gamma)$ such that for any $x\in E_F$,
\[
 \|\Upsilon(x)\|_{\mathrm{nor}}\ge (1-\eps)\|x\|.
\]
\item There exists a $\upsilon$-graded unital $*$-homomorphism
$\Upsilon:C^*(\F_\infty)\to A\otimes_{\mathrm{nor}}L(\Gamma)$
which does not factor through $C_r^*(\F_\infty)$.
\end{enumerate}
\end{prop}
\begin{proof}
\textup{(ii)$\Rightarrow$(iii).}
If every such $\Upsilon$ factored through $C_r^*(\F_\infty)$, letting $\eps\downarrow0$
in (ii) would give $\|x\|\le\|\lambda_{\F_\infty}(x)\|$ for all $x\in\bigcup_F E_F$,
contradicting the nonamenability of $\F_\infty$.

\smallskip\noindent\textup{(iii)$\Rightarrow$(i).}
This follows from Lemma~\ref{lem:diagonal}.

\smallskip\noindent\textup{(i)$\Rightarrow$(ii).}
Fix $F$ and $\eps>0$, and choose $\eta>0$ with $|F|\eta<\eps$.
We first construct a $\upsilon$-graded $\Upsilon$, commuting representations $\rho,R$
with $R$ normal and a unit vector $\xi\in H$ such that
$\|S_g\xi-\xi\|<\eta$ for $g\in F$, where $S_g=(\rho\cdot R)(\Upsilon_g)$.

Since $M=A^{**}$ is noninjective by \cite[Theorem~3]{CE}, we can apply the construction
of \cite[Theorem~5.6]{BV} in the form given in
\cite[Proposition~3.4]{RU}. Identifying the standard nonatomic base there with
$\widehat\Delta$ coordinatewise gives a projection $p\in M$ and a cocycle
$\alpha:\F_\infty\times X\to\U(pMp)$ for our shift, with $\alpha(g,\cdot)$
of finite range for each $g\in\F_\infty$.
Put $D=L^\infty(X,\mu)=L(N)$. For each free generator $s$, let
$c_{s,j}\in\U(M)$ be the distinct values of
$\alpha(s,\cdot)+1-p$ and put
$d_{s,j}=\mathbf1_{\{\alpha(s,\cdot)+1-p=c_{s,j}\}}\in D$.
By \cite[\S3.4]{RU} there are commuting normal unital representations
$\pi:M\to\B(H)$ and $R:L(\Gamma)\to\B(H)$ on a Hilbert space $H$ such that
the unitaries $T_s=\sum_j\pi(c_{s,j})R(v_s d_{s,j})$ define a representation
$T:\F_\infty\to\U(H)$, where $\U(H)=\U(\B(H))$.
The normality of $R$ follows from coarseness, while
the invariant state constructed in \cite[\S3.4]{RU} implies that $T$ admits
almost invariant unit vectors.
More precisely, $R$ is the restriction of a normal
action of the spatial tensor product $L(\Gamma)\vN L(\F_\infty)$
along the trace-preserving embedding
$d\mapsto d\otimes1$, $v_g\mapsto v_g\otimes\lambda_g$ ($d\in D$, $g\in\F_\infty$).

Let $I$ collect the generators occurring up to sign in reduced words for
$F$. Choose $\delta>0$ with $|g|\delta<\eta$ for $g\in F$ ($|g|$ is word length)
and a unit vector $\xi\in H$ with $\|(T_s-1)\xi\|<\delta/2$ for $s\in I$.

Put $\rho=\pi|_A$ and $\mathcal B=(\rho\cdot R)(A\odot\CC[N])\subset\B(H)$.
By normality of $\pi$ and $R$, we have $\rho(A)''=\pi(M)$ and
$R(\CC[N])''=R(D)$. Hence for each $s\in I$,
\[
 W_s:=R(v_s)^*T_s=\sum_j\pi(c_{s,j})R(d_{s,j})
 \in\U(\mathcal B'').
\]
Write $W_s=e^{iH_s}$ with $H_s=H_s^*\in\mathcal B''$ by Borel functional
calculus. By Kaplansky's density theorem, $H_s$ is the strong limit of a
uniformly bounded net in $\mathcal B_{\rm sa}$. Since $b\mapsto e^{ib}$ is
strongly continuous on norm-bounded sets of self-adjoint operators, we
can choose $b_s=b_s^*\in\mathcal B$ with $\|(e^{ib_s}-W_s)\xi\|<\delta/2$.
Lift $b_s$ to $h_s=h_s^*\in A\odot\CC[N]$ by taking the self-adjoint
part of a preimage. As $I$ is finite and $N$ locally finite, all $h_s$
are supported in a finite subgroup $N_0\le N$. Since
$A\odot\CC[N_0]\simeq\bigoplus_{\widehat{N_0}}A$ is already a $C^*$-algebra,
\[
 w_s=e^{ih_s}\in\U(A\odot\CC[N_0]),\qquad
 (\rho\cdot R)(w_s)=e^{ib_s}.
\]

Set $w_s=1$ for $s\notin I$ and define $\Upsilon$ by $\Upsilon_s=(1\otimes v_s)w_s$.
For $s\in I$, $S_s=R(v_s)e^{ib_s}$
and $T_s=R(v_s)W_s$, so
\[
 \|(S_s-1)\xi\|\le\|(e^{ib_s}-W_s)\xi\|+\|(T_s-1)\xi\|<\delta .
\]
Unitarity gives the same bound for $s^{-1}$, so telescoping gives
$\|S_g\xi-\xi\|\le |g|\delta<\eta$ for $g\in F$.

We now use absorption. Let $U:C^*(\F_\infty)\to\B(K)$ be a faithful unital
representation and put $U_g=U(u_g)$. The unitary $V$ on $\ell_2(\Gamma)\otimes K$
given by $V(\delta_t\otimes\zeta)=\delta_t\otimes U_{\upsilon(t)}\zeta$
satisfies $V(\lambda_t\otimes1)V^*=\lambda_t\otimes U_{\upsilon(t)}$.
Hence $\Delta_U(x)=V(x\otimes1)V^*$ defines a normal $*$-homomorphism
from $L(\Gamma)$ into $L(\Gamma)\vN\B(K)$.
Thus $R_U=(R\vN\id_{\B(K)})\circ\Delta_U$ is normal and commutes with
$\rho\otimes1$. By \eqref{eq:diagonal},
$((\rho\otimes1)\cdot R_U)(\Upsilon_g)=S_g\otimes U_g$.
For $x=\sum_{g\in F}c_gu_g$, compression to $\xi\otimes K$ gives
\[
 \|\Upsilon(x)\|_{\mathrm{nor}}
 \ge\Big\|\sum_{g\in F}c_gS_g\otimes U_g\Big\|
 \ge\|x\|-\eta\sum_{g\in F}|c_g|
 \ge(1-\eps)\|x\|,
\]
since $|\langle S_g\xi,\xi\rangle-1|<\eta$ and
$|c_g|=|\langle\lambda_{\F_\infty}(x)\delta_e,\delta_g\rangle|\le\|x\|$.
\end{proof}

\begin{remark}\label{rem:slice}
We record a consequence of Proposition~\ref{prop:diagonal}\textup{(ii)} that will be
used in the proofs of Proposition~\ref{prop:transfer} and Corollary~\ref{cor:two}.
Let $0<\eps<1$ and let $\Upsilon$ be as in \textup{(ii)}.
For any family $(X_g)_{g\in F}$ in a $C^*$-algebra $B$, we have
\begin{equation}\label{eq:slice}
 \Big\|\sum_{g\in F}\Upsilon_g\otimes X_g\Big\|_{(A\otimes_{\mathrm{nor}}L(\Gamma))\mn B}
 \ge(1-\eps)\Big\|\sum_{g\in F}X_g\Big\|.
\end{equation}
Indeed, by \textup{(ii)} and the trivial representation of $\F_\infty$,
there is a contractive linear functional $f$ on $\Upsilon(E_F)$ such that
$f(\Upsilon_g)=1-\eps$ for every $g\in F$. Since $\|f\|_{\cb}=\|f\|\le 1$,
applying $f\otimes\id_B$ gives \eqref{eq:slice}.
\end{remark}

\subsection{Transfer estimates for maximal tensor norms}

In \eqref{eq:diagonal} we will replace each $\lambda_t$ by a matrix $\pi_n(t)$.
The next lemma recovers $\lambda_t$ as a tensor factor by compression.

Fix a free ultrafilter $\omega$ on $\mathbb N$. For a sequence $(B_n)$ of
unital $C^*$-algebras and positive integers $m_n$, write
\[
 B_\omega=\prod_\omega B_n,\qquad
 P=\ell_\infty(\{\mathbb M_{m_n}(B_n)\}),\qquad
 P_\omega=\prod_\omega\mathbb M_{m_n}(B_n).
\]
We use norm ultraproducts and denote the class of a bounded sequence $(b_n)$
by $[b_n]$. We identify $B_\omega$ with its image in $P_\omega$ under
$[b_n]\mapsto[1_{m_n}\otimes b_n]$, where $1_k$ denotes the identity matrix
in $\mathbb M_k$. Write $Q_\omega:P\to P_\omega$ for the quotient map.

\begin{lem}\label{lem:compression}
Let $G$ be a countable residually finite group. There exist positive integers
$m_n$ and unitary representations $\pi_n:G\to\U(\mathbb M_{m_n})$ with the
following property. Given any $(B_n)$ as above, put $p_h=[\pi_n(h)\otimes1_{B_n}]$.
For any unitary representation $V:G\to\U(K)$ and any unital $*$-representation
$\sigma:B_\omega\to\B(K)$ with commuting ranges, there is a u.c.p.\ map
$\Phi:P_\omega\to L(G)\vN (V(G)\cup\sigma(B_\omega))''$ such that
\[
 \Phi(p_hb)=\lambda_h\otimes V(h)\sigma(b)
 \qquad(h\in G,\ b\in B_\omega).
\]
\end{lem}

\begin{proof}
Choose finite-index normal subgroups $G_n$ of $G$ decreasing to $\{e\}$.
Put $m_n=[G:G_n]$ and let $\pi_n$ act by left translation on $\ell_2(G/G_n)$.
With $\tr_k$ denoting the normalized trace on $\mathbb M_k$, the u.c.p.\ map
\[
 \mathcal E:P_\omega\longrightarrow B_\omega,\qquad
 \mathcal E([y_n])=[(\tr_{m_n}\otimes\id_{B_n})(y_n)]
\]
satisfies $\mathcal E(p_s^*p_g)=\delta_{s,g}1$ since
$\tr_{m_n}(\pi_n(s)^*\pi_n(g))=\mathbf1_{G_n}(s^{-1}g)\to\delta_{s,g}$.
Let $(\Pi,\mathcal H,J)$ be a Stinespring dilation of $\sigma\circ\mathcal E$.
Thus $J^*\Pi(y)J=\sigma(\mathcal E(y))$, and the trace identity gives an isometry
\[
 W:\ell_2(G)\otimes K\longrightarrow\mathcal H,\qquad
 W(\delta_g\otimes\xi)=\Pi(p_g)JV(g)^*\xi.
\]
The matrix entries of $\Phi(y)=W^*\Pi(y)W$ are
\[
 \Phi(y)_{s,g}=V(s)\sigma(\mathcal E(p_s^*yp_g))V(g)^*.
\]
Since $\mathcal E(p_h^*yp_h)=\mathcal E(y)$ and $V(h)$ commutes with
$\sigma(B_\omega)$, we have $\Phi(y)_{sh,gh}=\Phi(y)_{s,g}$.
Thus $\Phi(y)$ commutes with all $r_h\otimes1_K$ and its entries lie in
$(V(G)\cup\sigma(B_\omega))''$, giving the asserted range.
Finally, $\mathcal E(p_s^*p_hbp_g)=\delta_{s,hg}b$ gives the formula for $\Phi(p_hb)$.
\end{proof}

Put $B_\infty=\ell_\infty(\{B_n\})$ and let $q_\omega:B_\infty\to B_\omega$
be the quotient map. Since the two factors have commuting images, the following
formulas define unital $*$-homomorphisms
\[
\begin{aligned}
 \mu_\infty:\ell_\infty(\{\mathbb M_{m_n}\})\mx B_\infty&\longrightarrow P,&
 \mu_\infty((c_n)\otimes(b_n))&=(c_n\otimes b_n)_n,\\
 \mu_\omega:\ell_\infty(\{\mathbb M_{m_n}\})\mx B_\omega&\longrightarrow P_\omega,&
 \mu_\omega((c_n)\otimes[b_n])&=[c_n\otimes b_n].
\end{aligned}
\]
Let $A$ be a unital $C^*$-algebra and $G$ a discrete group.
A unital $*$-homomorphism
\[
 \varphi:C^*(G)\longrightarrow A\mx\ell_\infty(\{\mathbb M_{m_n}\})
\]
induces unital $*$-homomorphisms
\[
\begin{aligned}
 \varphi_\infty &: C^*(G)\mx B_\infty\longrightarrow A\mx P,\\
 \varphi_\omega &: C^*(G)\mx B_\omega\longrightarrow A\mx P_\omega
\end{aligned}
\]
given by $\varphi_\infty=(\id_A\otimes\mu_\infty)(\varphi\otimes\id_{B_\infty})$
and $\varphi_\omega=(\id_A\otimes\mu_\omega)(\varphi\otimes\id_{B_\omega})$.
Thus $(\id_A\otimes Q_\omega)\varphi_\infty=\varphi_\omega(\id\otimes q_\omega)$.
Write $\varphi_n:C^*(G)\to\mathbb M_{m_n}(A)$ for the $n$-th coordinate
of $\varphi$ after flipping the matrix factor.
We write $E_F\mx B_\omega$ for the closure of $E_F\odot B_\omega$ in $C^*(G)\mx B_\omega$.

\begin{prop}\label{prop:transfer}
Let $A$ be a separable unital $C^*$-algebra. The following are equivalent.
\begin{enumerate}
\item $A$ is nonnuclear.
\item For every finite $F\subset\F_\infty$ and every $\eps>0$, there exist
positive integers $m_n$ and a unital $*$-homomorphism
$\varphi:C^*(\F_\infty)\to A\mx\ell_\infty(\{\mathbb M_{m_n}\})$
such that for every sequence $(B_n)$ of
unital $C^*$-algebras the restriction of $\varphi_\omega$ to $E_F\mx B_\omega$
is injective and
\[
 \big\|(\varphi_\omega|_{E_F\mx B_\omega})^{-1}\big\|\leq1+\eps.
\]
\end{enumerate}
\end{prop}

\begin{proof}
\textup{(i)$\Rightarrow$(ii).}
Since $\Delta$ is abelian and both $\Delta$ and $\F_\infty$ are residually
finite, so is $\Gamma$ by \cite[Theorem~3.2]{Gruenberg}. Apply
Lemma~\ref{lem:compression} to $\Gamma$ to fix $(m_n)$ and $(\pi_n)$.
Given $F$ and $\eps>0$, choose $\Upsilon$ as in Proposition~\ref{prop:diagonal}\textup{(ii)}
with $\eta=\eps/(1+\eps)$ in place of $\eps$. The representation
$\pi(t)=(\pi_n(t))_n$ induces a $*$-homomorphism
$\CC[\Gamma]\to\ell_\infty(\{\mathbb M_{m_n}\})$.
Thus substituting $\pi(t)$ for $\lambda_t$ in \eqref{eq:diagonal} preserves
the group relations and defines a unital $*$-homomorphism
\[
 \varphi:C^*(\F_\infty)\longrightarrow A\mx\ell_\infty(\{\mathbb M_{m_n}\}),\qquad
 \varphi(u_g)=\sum_{t\in\upsilon^{-1}(g)}a_{g,t}\otimes\pi(t).
\]
Fix $(B_n)$. For $b\in B_\omega$ we have
$\varphi_\omega(u_g\otimes b)=\sum_{t\in\upsilon^{-1}(g)}a_{g,t}\otimes p_tb$.

Represent $C^*(\F_\infty)\mx B_\omega$ faithfully and unitally on $K$ by
commuting representations $U,\sigma$. Write $U(g)=U(u_g)$ and apply
Lemma~\ref{lem:compression} with $V=U\circ\upsilon$ and $\sigma$.
Choose a faithful representation $\rho\cdot R$ of $A\otimes_{\mathrm{nor}}L(\Gamma)$ on $H$ with
$R$ normal by taking a direct sum of pairs defining the normal tensor norm.
Since $\rho(A)$ commutes with $R(L(\Gamma))$, the formula
\[
 \Psi(a\otimes y)=(\rho(a)\otimes1)(R\vN\id_{\B(K)})(\Phi(y))
\]
defines a u.c.p.\ map $\Psi:A\mx P_\omega\to\B(H\otimes K)$ by functoriality
of $\mx$ for u.c.p.\ maps and multiplication of commuting factors.
For $x=\sum_{g\in F}u_g\otimes b_g\in E_F\odot B_\omega$, put
$X_g=U(g)\sigma(b_g)$. Since $V(t)=U(g)$ whenever $t\in\upsilon^{-1}(g)$,
Lemma~\ref{lem:compression} gives
\[
 \Psi(\varphi_\omega(x))=\sum_{g\in F}(\rho\cdot R)(\Upsilon_g)\otimes X_g.
\]
By faithfulness and \eqref{eq:slice},
\[
 \|\varphi_\omega(x)\|_{\max}
 \ge\Big\|\sum_{g\in F}\Upsilon_g\otimes X_g\Big\|_{(A\otimes_{\mathrm{nor}}L(\Gamma))\mn\B(K)}
 \ge(1-\eta)\Big\|\sum_{g\in F}X_g\Big\|
 =(1+\eps)^{-1}\|x\|_{\max}.
\]
This proves \textup{(ii)} by density.

\smallskip\noindent\textup{(ii)$\Rightarrow$(i).}
We first record a consequence of \textup{(ii)}.
Let $x_n=\sum_{g\in F}u_g\otimes b_{g,n}\in E_F\odot B_n$ with
$\sup_n\|x_n\|_{\max}<\infty$.
Fourier coefficient extraction gives $\|b_{g,n}\|\le\|x_n\|_{\min}\le\|x_n\|_{\max}$.
Put
\[
 y=\sum_{g\in F}u_g\otimes(b_{g,n})_n\in E_F\odot B_\infty,\quad
 x=(\id\otimes q_\omega)y,\quad z=\varphi_\infty(y)\in A\mx P.
\]
Then $(\id_A\otimes Q_\omega)z=\varphi_\omega(x)$ and the $n$-th coordinate of
$z$ is $z_n=(\varphi_n\otimes\id_{B_n})x_n$.
The commuting maps $a\mapsto[a\otimes1]$ and $[b_n]\mapsto[1\otimes b_n]$
induce a $*$-homomorphism $C^*(\F_\infty)\mx B_\omega\to
\prod_\omega(C^*(\F_\infty)\mx B_n)$ sending $x$ to $[x_n]$. Thus
\begin{equation}\label{eq:transfer}
 \|z\|_{A\mx P}\ge\|\varphi_\omega(x)\|_{A\mx P_\omega}
 \ge(1+\eps)^{-1}\|x\|_{\max}
 \ge(1+\eps)^{-1}\lim_{n\to\omega}\|x_n\|_{\max}.
\end{equation}

Suppose now that $A$ is nuclear. Take $B_n=B$ and $x_n=x_0\in E_F\odot B$
for any unital $C^*$-algebra $B$. By \eqref{eq:transfer} and the block
diagonal representation of $P$,
\[
 (1+\eps)^{-1}\|x_0\|_{\max}\le\|z\|_{\max}=\|z\|_{\min}
 =\sup_n\|(\varphi_n\otimes\id_B)x_0\|_{\min}\le\|x_0\|_{\min}.
\]
Letting $\eps\downarrow0$ and using density would give nuclearity of
$C^*(\F_\infty)$.
\end{proof}

To prove Theorem~\ref{thm:tensor}, we need a two-factor version of
Proposition~\ref{prop:transfer}\textup{(ii)}. The key point is that
$\varphi_\omega$ takes values in $(A\mx B)\mx P_\omega$, while the image
of $\varphi_\omega(x)$ in $(A\mn B)\mx P_\omega$ still has norm at least
$(1+\eps)^{-1}\|x\|_{\max}$.

\begin{cor}\label{cor:two}
Let $A$ and $B$ be separable unital nonnuclear $C^*$-algebras and let
$q:A\mx B\to A\mn B$ be the canonical quotient.
For every finite $F\subset\F_\infty\times\F_\infty$ and every $\eps>0$, there exist positive integers
$m_n$ and a unital $*$-homomorphism
\[
 \varphi:C^*(\F_\infty\times\F_\infty)\longrightarrow (A\mx B)\mx\ell_\infty(\{\mathbb M_{m_n}\})
\]
such that for every sequence $(B_n)$ of unital $C^*$-algebras the restriction
of $(q\otimes\id)\varphi_\omega$ to $E_F\mx B_\omega$ is injective and
\begin{equation}\label{eq:two}
 \left\|
 \left(
 \left.(q\otimes\id)\varphi_\omega
 \right|_{E_F\mx B_\omega}
 \right)^{-1}
 \right\|\leq1+\eps.
\end{equation}
\end{cor}

\begin{proof}
Write $D_{\max}=A\mx B$ and $D_{\min}=A\mn B$.
Apply Lemma~\ref{lem:compression} to the countable residually finite group
$\Gamma\times\Gamma$ to fix $(m_n)$ and $(\pi_n)$.
Let $F_1,F_2$ be the coordinate projections of $F$. Apply
Proposition~\ref{prop:diagonal}\textup{(ii)} to $A,F_1$ and $B,F_2$ with
$\delta=1-(1+\eps)^{-1/2}$ in place of $\eps$, obtaining $\Upsilon_1$ and $\Upsilon_2$.
Write $\Upsilon_{i,g}=\Upsilon_i(u_g)$ for $i=1,2$ and $g\in\F_\infty$.
Regrouping the tensor factors, put
\[
 \Upsilon_{(g,h)}=\Upsilon_{1,g}\otimes \Upsilon_{2,h}\in D_{\max}\odot\CC[\Gamma\times\Gamma]
 \qquad(g,h\in\F_\infty).
\]
Its support lies in $\upsilon^{-1}(g)\times\upsilon^{-1}(h)$ by \eqref{eq:diagonal}.
As in the proof of Proposition~\ref{prop:transfer}, substituting
$\pi(t,u)=(\pi_n(t,u))_n$ for $\lambda_{(t,u)}$ defines the unital
$*$-homomorphism $\varphi$ in the statement.

Fix $(B_n)$ and represent $C^*(\F_\infty\times\F_\infty)\mx B_\omega$ faithfully and unitally on $K$
by commuting representations $U,\sigma$. Write $U(s)=U(u_s)$ and let $\Phi$ be the
u.c.p.\ map given by Lemma~\ref{lem:compression} with $V=U\circ(\upsilon\times\upsilon)$ and $\sigma$.
Represent $A\otimes_{\mathrm{nor}}L(\Gamma)$ and $B\otimes_{\mathrm{nor}}L(\Gamma)$ faithfully by $\rho_i\cdot R_i$ on $H_i$,
$i=1,2$, with $R_i$ normal. On $H=H_1\otimes H_2$, the spatial representation
$\rho=\rho_1\otimes\rho_2$ of $D_{\min}$ commutes with the normal representation
$R=R_1\vN R_2$ of $L(\Gamma\times\Gamma)$. Thus the u.c.p.\ map
$T=(R\vN\id_{\B(K)})\circ\Phi$ takes values in $(\rho(D_{\min})\otimes 1_K)'$.
By functoriality of $\mx$ and multiplication of commuting factors, we obtain
a u.c.p.\ map
\[
 \Psi:D_{\min}\mx P_\omega\longrightarrow\B(H\otimes K),\qquad
 \Psi(d\otimes y)=(\rho(d)\otimes 1_K)T(y).
\]

For $x=\sum_{s\in F}u_s\otimes b_s\in E_F\odot B_\omega$, put
$X_s=U(s)\sigma(b_s)$. For $(g,h)\in F$, whenever $\upsilon(t)=g$ and
$\upsilon(u)=h$, we have $V(t,u)=U(g,h)$, so Lemma~\ref{lem:compression} gives
\[
 T(p_{(t,u)}b_{(g,h)})
 =R_1(\lambda_t)\otimes R_2(\lambda_u)\otimes X_{(g,h)}.
\]
Expanding $\Upsilon_{1,g}$ and $\Upsilon_{2,h}$ as in \eqref{eq:diagonal}
and using the definition of $\Psi$, we obtain
\[
 \Psi\big((q\otimes\id_{P_\omega})\varphi_\omega(x)\big)
 =\sum_{(g,h)\in F}(\rho_1\cdot R_1)(\Upsilon_{1,g})
 \otimes(\rho_2\cdot R_2)(\Upsilon_{2,h})\otimes X_{(g,h)}.
\]
Since $\Psi$ is contractive and $(\rho_1\cdot R_1)\otimes(\rho_2\cdot R_2)$ is
faithful on $(A\otimes_{\mathrm{nor}}L(\Gamma))\mn (B\otimes_{\mathrm{nor}}L(\Gamma))$,
we obtain
\[
 \|(q\otimes\id)\varphi_\omega(x)\|_{\max}
 \ge\Big\|\sum_{(g,h)\in F}\Upsilon_{1,g}\otimes \Upsilon_{2,h}\otimes X_{(g,h)}\Big\|_{\min}.
\]
Extend $X_{(g,h)}$ by zero to $F_1\times F_2$
and apply \eqref{eq:slice} first to $\Upsilon_1$ and then to $\Upsilon_2$.
The right-hand side is at least $(1-\delta)^2\|\sum_{s\in F}X_s\|$.
Since $(1-\delta)^2=(1+\eps)^{-1}$, we obtain
\[
 \|x\|_{\max}\leq(1+\eps)\|(q\otimes\id)\varphi_\omega(x)\|_{\max}
 \qquad(x\in E_F\odot B_\omega).
\]
This gives injectivity and \eqref{eq:two} by density.
\end{proof}

\section{Matrix amplifications and local embeddings}\label{sec:matrix}

\subsection{Uniform estimates on finite sets of words}
Let $A$ be a separable unital $C^*$-algebra. For a family $(D_i)_i$
of $C^*$-algebras, write $z_i\in A\odot D_i$ for the $i$-th coordinate of
$z\in A\odot\ell_\infty(\{D_i\})$. By Pisier's theorem
\cite[Theorem~1.2]{PL}, $A$ has the LP if and only if for every such family
\begin{equation}\label{eq:product}
 \|z\|_{A\mx\ell_\infty(\{D_i\})}=\sup_i\|z_i\|_{A\mx D_i}
 \qquad\Big(z\in A\odot\ell_\infty(\{D_i\})\Big).
\end{equation}
Amplifying this isometric coordinate map shows that $\mathbb M_k(A)$ inherits the LP.

Similarly, $A$ has the LLP if and only if \eqref{eq:product} holds for every
family of matrix algebras $D_i=\mathbb M_{k_i}$. Indeed, the right-hand side is then
$\|z\|_{\min}$ and $\ell_\infty(\{D_i\})$ has the WEP, so the LLP implies
\eqref{eq:product} by \cite[Corollary~3.17]{O}. Conversely, it suffices to take
$D_i=\mathbb M_i$ for $i\ge1$, since $\ell_\infty(\{\mathbb M_i\}_{i\ge1})$ can replace $\B(\ell_2)$
in Kirchberg's criterion \cite{K} (see \cite[Remarks~1.16 and~1.17]{PL}).

\begin{prop}\label{prop:stable}
Let $A$ be a separable unital nonnuclear $C^*$-algebra.
Fix a finite set $F\subset\F_\infty$ and $\eps>0$.
\begin{enumerate}[label=\textup{\alph*.}]
\item If $A$ has the LLP, there exist an integer $k\geq1$ and a unital
$*$-homomorphism $\varphi:C^*(\F_\infty)\to\mathbb M_k(A)$ whose restriction
to $E_F$ is injective and satisfies $\|(\varphi|_{E_F})^{-1}\|_{\cb}\leq1+\eps$.
\item If $A$ has the LP, $k$ and $\varphi$ can be chosen so that
$\|(\varphi|_{E_F})^{-1}\|_{\mb}\leq1+\eps$.
\end{enumerate}
\end{prop}

\begin{proof}
In part~\textup{a.}\ let $D$ range over all matrix algebras. In part~\textup{b.}\ take $D=C^*(\F_\infty)$. Since matrix algebras are nuclear, the definitions
of the cb- and mb-norms reduce both assertions to finding $k$ and $\varphi$
such that
\begin{equation}\label{eq:stable}
 \|x\|_{C^*(\F_\infty)\mx D}
 \leq (1+\eps)\|(\varphi\otimes\id_D)x\|_{\mathbb M_k(A)\mx D}
 \qquad (x\in E_F\odot D).
\end{equation}
Taking $x=a\otimes1_D$ with $a\in E_F$ gives injectivity on $E_F$.

Choose $0<\eta<\eps$ and apply Proposition~\ref{prop:transfer} with error
$\eta$ to obtain $\psi:C^*(\F_\infty)\to A\mx\ell_\infty(\{\mathbb M_{m_n}\})$.
If none of its coordinates $\psi_n$ satisfies \eqref{eq:stable}, choose for
each $n$ a coefficient algebra $B_n$ as above and $x_n\in E_F\odot B_n$ with
\[
 \|x_n\|_{\max}=1,\qquad
 \|(\psi_n\otimes\id_{B_n})x_n\|_{\max}<(1+\eps)^{-1}.
\]
Form $z=\psi_\infty(y)\in A\mx P$ as in the proof of \eqref{eq:transfer}.
Its coordinates are $z_n=(\psi_n\otimes\id_{B_n})x_n$.
In part~\textup{a.}\ each $\mathbb M_{m_n}(B_n)$ is a matrix algebra, so
\eqref{eq:product} extends by continuity to $A\mx P$ in both cases.
Together with \eqref{eq:transfer} this gives the contradiction
\[
 (1+\eta)^{-1}\leq\|z\|_{A\mx P}=\sup_n\|z_n\|_{\max}\leq(1+\eps)^{-1}.
 \qedhere
\]
\end{proof}

\begin{proof}[\proofanchor{proof:exact}Proof of Theorem~\ref{thm:exact}]
Let $A$ be an exact $C^*$-algebra with the LLP. First suppose that $A$ is
separable and unital. Let $F$ consist of three distinct free generators of
$\F_\infty$. The exactness constant of
$E_F$ is at least $3/(2\sqrt2)$ by \cite[Theorems~1 and~7]{PE}.
If $A$ were nonnuclear, we could apply part~\textup{a.}~of
Proposition~\ref{prop:stable} with $1+\eps<3/(2\sqrt2)$.
Since $\varphi|_{E_F}$ is completely contractive and $\mathbb M_k(A)$ is exact,
the exactness constant of $E_F$ would be at most
$\|(\varphi|_{E_F})^{-1}\|_{\cb}\leq1+\eps$, a contradiction.

In general, exactness and the LLP pass to the unitization, and
nuclearity passes to ideals. We may therefore assume that $A$ is unital.
Let $B$ be a $C^*$-algebra and $t\in A\odot B$. Apply \cite[Proposition~8.1]{PL}
to the span of $1_A$ and the left coefficients in a finite tensor decomposition of $t$.
We obtain a separable unital $C^*$-subalgebra $A_0\subseteq A$ with $t\in A_0\odot B$
such that $A_0\mx D\to A\mx D$ is isometric for every $C^*$-algebra $D$.
For $x\in A_0\odot\B(\ell_2)$, we have
\[
 \|x\|_{A_0\mx\B(\ell_2)}=\|x\|_{A\mx\B(\ell_2)}
 =\|x\|_{A\mn\B(\ell_2)}=\|x\|_{A_0\mn\B(\ell_2)}
\]
where the first equality follows from the isometry for $D=\B(\ell_2)$,
the second from the LLP of $A$ and the third from the injectivity
of the minimal tensor product. Thus $A_0$ has the LLP by
Kirchberg's criterion \cite[Corollary~3.17(ii)]{O}. Since $A_0$ is exact, it is nuclear by the
separable case. Thus
\[
 \|t\|_{A\mx B}=\|t\|_{A_0\mx B}
 =\|t\|_{A_0\mn B}=\|t\|_{A\mn B},
\]
which proves nuclearity of $A$.
\end{proof}

\begin{proof}[\proofanchor{proof:wep}Proof of Theorem~\ref{thm:wep}]
If $A$ is nonunital, it has the WEP if and only if its unitization $A^1$
does. The same holds for (ii), since the split extension
$0\to A\to A^1\to\CC\to0$ remains exact after tensoring with $L$ for
both tensor norms. We may thus assume that $A$ is unital.

Since the LP implies the LLP, (i) implies (ii) by \cite[Corollary~3.17(i)]{O}.
For the converse we use part~\textup{b.}~of Proposition~\ref{prop:stable}
(cf.\ Pisier \cite[Remark~2.11]{PGL}).
Assume (ii). Amplifying the canonical isomorphism $L\mx A\to L\mn A$ gives
$\mathbb M_k(L)\mx A=\mathbb M_k(L)\mn A$ for every $k\geq1$.
Fix a finite set $F\subset\F_\infty$ and $\eps>0$. Choose $k$ and
$\varphi:C^*(\F_\infty)\to\mathbb M_k(L)$ with $\varphi|_{E_F}$ injective and
$\|(\varphi|_{E_F})^{-1}\|_{\mb}\leq1+\eps$.
By \cite[Proposition~2.1]{PL}, this bound gives \eqref{eq:stable}
with $L$ in place of $A$ for every $C^*$-algebra $D$.
Taking $D=A$, we obtain for $x\in E_F\odot A$
\[
\begin{aligned}
 \|x\|_{C^*(\F_\infty)\mx A}
 &\leq (1+\eps)\|(\varphi\otimes\id_A)x\|_{\mathbb M_k(L)\mx A}\\
 &=(1+\eps)\|(\varphi\otimes\id_A)x\|_{\mathbb M_k(L)\mn A}
 \leq(1+\eps)\|x\|_{C^*(\F_\infty)\mn A}.
\end{aligned}
\]
Letting $\eps\downarrow0$ and using the density of $\bigcup_F E_F\odot A$
in $C^*(\F_\infty)\mx A$, we obtain $C^*(\F_\infty)\mn A=C^*(\F_\infty)\mx A$.
Thus $A$ has the WEP by \cite[Corollary~3.17(iii)]{O}.
\end{proof}

\subsection{Approximate inverses on generators}
Write $s_1,s_2,\ldots$ for the free generators of $\F_\infty$ and put $u_i=u_{s_i}$.
The matrix size $k$ and the unitaries in $\mathbb M_k(A)$ can be chosen before the target unitaries.

\begin{cor}\label{cor:targets}
Let $A$ be a separable unital nonnuclear $C^*$-algebra.
Fix an integer $r\geq1$ and $\delta>0$.
\begin{enumerate}[label=\textup{\alph*.}]
\item If $A$ has the LLP, there exist an integer $k\geq1$ and unitaries
$Z_1,\ldots,Z_r\in\mathbb M_k(A)$ such that for any unitaries
$T_1,\ldots,T_r\in\B(\ell_2)$ there is a u.c.p.\ map
$\gamma:\mathbb M_k(A)\to\B(\ell_2)$ satisfying
\begin{equation}\label{eq:targets}
 \max_{i\leq r}\|\gamma(Z_i)-T_i\|<\delta .
\end{equation}
\item If $A$ has the LP, $k$ and the $Z_i$ can be chosen so that for every
unital $C^*$-algebra $B$ and all unitaries $T_1,\ldots,T_r\in B$ there is
a u.c.p.\ map $\gamma:\mathbb M_k(A)\to B$ satisfying \eqref{eq:targets}.
\end{enumerate}
\end{cor}

\begin{proof}
Put $F=\{e,s_1^{\pm1},\dots,s_r^{\pm1}\}$ and $m=2r+1$.
Choose $0<\eps<1/(2m)$ with $8m\eps<\delta/2$.
Apply Proposition~\ref{prop:stable} to $F$ and $\eps$, using part~\textup{a.}~in the LLP case and part~\textup{b.}~in the LP case.
Put $Z_i=\varphi(u_i)$ for $1\leq i\leq r$. Since $\varphi|_{E_F}$ is injective,
$\varphi(E_F)$ is an operator system of dimension $m$.

Take $B=\B(\ell_2)$ in the LLP case and any unital $C^*$-algebra $B$ in the LP case.
For $T_1,\ldots,T_r\in\U(B)$, the assignment $u_i\mapsto T_i$ for $i\leq r$
extends to a unital $*$-homomorphism $\pi:C^*(\F_\infty)\to B$.
The unital self-adjoint map $v=\pi\circ(\varphi|_{E_F})^{-1}:\varphi(E_F)\to B$
satisfies $\|v\|_{\mb}\leq1+\eps$ in both cases.
Indeed, in the LLP case $\|v\|_{\mb}=\|v\|_{\cb}\leq1+\eps$
by \cite[Corollary~2.2]{PL}, and in the LP case the bound follows directly
from $\|(\varphi|_{E_F})^{-1}\|_{\mb}\leq1+\eps$.

By \cite[Lemma~2.19]{PL} there is a unital maximally positive map
$v_0:\varphi(E_F)\to B$ with $\|v_0-v\|_{\mb}\le8m\eps$.
For the definition of maximal positivity, see \cite[p.~7, after Remark~3.2]{PR}.
In the LLP case Arveson's theorem extends $v_0$ to a u.c.p.\ map
$\gamma:\mathbb M_k(A)\to\B(\ell_2)$. In the LP case $\mathbb M_k(A)$ is separable
with the LP, so \cite[Theorems~4.1 and~4.10]{PL} yield a u.c.p.\ map
$\gamma:\mathbb M_k(A)\to B$ with $\|\gamma|_{\varphi(E_F)}-v_0\|<\delta/2$.
Since $v(Z_i)=T_i$, the error in both cases is at most $8m\eps+\delta/2<\delta$.
\end{proof}

\begin{remark}\label{rem:generators}
Let $A$ and $B$ be unital $C^*$-algebras and
suppose that $A$ is generated by a set $U$ of unitaries. Let $\pi:A\to B$ be
a unital $*$-homomorphism and $v_n:A\to B$ a sequence of u.c.p.\ maps. If
\[
 \lim_{n\to\infty}\|v_n(u)-\pi(u)\|=0
 \qquad (u\in U),
\]
then $v_n\to\pi$ in the point-norm topology.

Indeed, let $\iota:B\to\ell_\infty(B)/c_0(B)$ be the canonical embedding by
constant sequences. Consider the u.c.p.\ map
\[
 v:A\longrightarrow\ell_\infty(B)/c_0(B),
 \qquad v(x)=(v_n(x))_n+c_0(B).
\]
By assumption, $v(u)=\iota(\pi(u))$ is unitary for every $u\in U$.
Thus the multiplicative domain of $v$ contains $U$ and hence equals $A$.
Since the two $*$-homomorphisms $v$ and $\iota\circ\pi$ agree on $U$,
they agree on $A$, as desired.

In particular, any countable set of unitary generators is hyperrigid in the
sense of Arveson~\cite[Definition~1.1]{Arv}.
\end{remark}

\begin{remark}\label{rem:properly-infinite}
At this point, we can already prove Theorems~\ref{thm:Acb} and~\ref{thm:Amb} under the
additional assumption that $A$ is properly infinite. Indeed, in this case
we may take $k=1$ in Corollary~\ref{cor:targets}. Given $k$ and $Z_1,\ldots,Z_r$ as above, choose a row $V$ of $k$ isometries in $A$
with pairwise orthogonal ranges. Since $V^*V=1$, $z_i=VZ_iV^*+1-VV^*$ is unitary
and $V^*z_iV=Z_i$. Thus $a\mapsto\gamma(V^*aV)$ is u.c.p.\ and sends $z_i$ to $\gamma(Z_i)$.
Take $r=n$, $\delta=1/n$ and $T_i=j(u_i)$ in part~\textup{a.}\ or $T_i=u_i$ in part~\textup{b.}
By freeness, $u_i\mapsto z_i$ ($i\le n$) extends to a unital $*$-homomorphism into $A$.
Remark~\ref{rem:generators} gives (i)$\Rightarrow$(iv) in both theorems. The remaining implications
hold in general (see Section~\ref{sec:end}). The purpose of Section~\ref{sec:remove}
is to remove the assumption of proper infiniteness.
\end{remark}

\section{Tensor products and detection of nuclearity}\label{sec:tensor}

We are almost ready to prove Th.~\ref{thm:tensor}, Cor.~\ref{cor:groups} and Th.~\ref{thm:nuctest}.

\begin{lem}\label{lem:obstruction}
Let $A$ and $B$ be separable unital nonnuclear $C^*$-algebras.
The canonical quotient $q:A\mx B\to A\mn B$ does not induce a contractive map
\[
 q\otimes\id_{\B(\ell_2)}:(A\mx B)\mn\B(\ell_2)
       \longrightarrow (A\mn B)\mx\B(\ell_2).
\]
\end{lem}

\begin{proof}
Suppose such a map exists. Set $G=\F_\infty\times\F_\infty$.
Fix $\eps>0$, a finite $F\subset G$ and $x\in E_F\odot\B(\ell_2)$.
Apply Corollary~\ref{cor:two} with $B_n=\B(\ell_2)$ for every $n$.
Obtain $y\in E_F\odot B_\infty$ from $x$ by replacing each coefficient
by the corresponding constant sequence. Put
\[
 x_\omega=(\id\otimes q_\omega)y,\qquad z=\varphi_\infty(y)\in(A\mx B)\mx P.
\]
As in the proof of \eqref{eq:transfer}, $\|x_\omega\|_{\max}\ge\|x\|_{\max}$.
Moreover, $(q\otimes\id)\varphi_\omega(x_\omega)=(q\otimes Q_\omega)z$.

Identify $\ell_2$ with $\bigoplus_n(\ell_2^{m_n}\otimes\ell_2)$.
Diagonal compression is a u.c.p.\ left inverse to the block diagonal inclusion
$P\hookrightarrow\B(\ell_2)$. By functoriality, the assumed contractivity
holds with $P$ in place of $\B(\ell_2)$. Thus \eqref{eq:two} gives
\[
\begin{aligned}
 (1+\eps)^{-1}\|x\|_{\max}
 &\leq\|(q\otimes\id)\varphi_\omega(x_\omega)\|_{\max}
 \leq\|(q\otimes\id_P)z\|_{\max}\\
 &\leq\|z\|_{\min}
 =\sup_n\|(\varphi_n\otimes\id)x\|_{\min}
 \leq\|x\|_{\min}.
\end{aligned}
\]
Here $\|z\|_{\min}$ is the norm of the canonical image of $z$ in
$(A\mx B)\mn P$, computed using the block diagonal representation of $P$.
Letting $\eps\downarrow0$ and using density gives the LLP for $C^*(G)$
by Kirchberg's criterion \cite[Corollary~3.17]{O}. Sending all but the first
two free generators in each factor to the identity exhibits $C^*(\F_2\times\F_2)$
as a retract of $C^*(G)$. Since the LLP passes to retracts, this contradicts
\cite{Ioana,Ma,RM}.
\end{proof}

\begin{proof}[Proof of Theorem~\ref{thm:tensor}]
For each $C^*$-norm $\alpha$ on $A\odot B$, write $D_\alpha=A\otimes_\alpha B$.
The canonical quotient $q$ factors as $D_{\max}\to D_\alpha\to D_{\min}$.
If $D_\alpha$ has the LLP, then
\[
 D_{\max}\mn\B(\ell_2)\longrightarrow D_\alpha\mn\B(\ell_2)
 =D_\alpha\mx\B(\ell_2)\longrightarrow D_{\min}\mx\B(\ell_2)
\]
is a contractive map extending $q\otimes\id_{\B(\ell_2)}$. Lemma~\ref{lem:obstruction} forces one factor to
be nuclear. Each factor is a u.c.p.\ retract of $D_\alpha$ by composing
$D_\alpha\to D_{\min}$ with a state slice on the other factor. Both
lifting properties pass to such retracts by composition of lifts. Since
the LP implies the LLP, this proves necessity for both properties.

Conversely, if one factor is nuclear the tensor norm is unique.
Both the LLP and, in the separable case, the LP are preserved under
tensoring with a nuclear algebra \cite[remark following Corollary~3.17]{O}.
Taking $B=A$ gives the equivalence following Theorem~\ref{thm:tensor},
since separable nuclear $C^*$-algebras have the LP by the Choi--Effros lifting theorem \cite{CL}.
\end{proof}

\begin{proof}[Proof of Corollary~\ref{cor:groups}]
Let $H\times K\subseteq G$ with $H$ and $K$ nonamenable. By Lance's theorem
\cite{Lance} and the fact that nuclearity passes to quotients, neither
$C^*(H)$ nor $C^*(K)$ is nuclear. Theorem~\ref{thm:tensor} therefore implies that
$C^*(H\times K)=C^*(H)\mx C^*(K)$ fails the LLP.
By \cite[Proposition~1.2]{Rieffel}, restriction to $H\times K$
extends to a conditional expectation from $C^*(G)$ onto $C^*(H\times K)$.
Since the LLP passes to u.c.p.\ retracts, $C^*(G)$ fails the LLP.

Finally, $F$ is nonamenable by \cite[Theorem~1.1]{ThompsonF}. The two copies
of $F$ supported on the two halves of $[0,1]$ give an embedding
$F\times F\hookrightarrow F\subset T\subset V$.
\end{proof}

\begin{proof}[Proof of Theorem~\ref{thm:nuctest}]
Nuclearity gives (ii). Conversely, assume (ii).
We first reduce to the case where $A$ is separable and unital.
By split exactness as in the proof of Theorem~\hyperlink{proof:wep}{\ref*{thm:wep}}, (ii) passes to $A^1$.
Since nuclearity passes to ideals, we may assume that $A$ is unital.
As in the proof of Theorem~\hyperlink{proof:exact}{\ref*{thm:exact}}, each finite subset of $A$ lies in a
separable unital $C^*$-subalgebra $A_0\subseteq A$ such that $A_0\mx D\to A\mx D$
is isometric for every $C^*$-algebra $D$ \cite[Proposition~8.1]{PL}.
Taking $D=M\mx N$ and using injectivity of the minimal tensor product shows
that $A_0$ satisfies (ii). Nuclearity of all such $A_0$ implies nuclearity of $A$,
so we may assume that $A$ is also separable.

We next show that (ii) also holds for $M=N=\B(\ell_2)$.
The given unital complete isometries are complete order embeddings,
so Arveson's theorem \cite[Theorem~2.2]{O} gives u.c.p.\ left inverses.
Thus $\B(\ell_2)\mx\B(\ell_2)$ is a u.c.p.\ retract of $M\mx N$.
By functoriality of both tensor products \cite[Corollary~2.4]{O}, (ii) gives
\begin{equation}\label{eq:detectB}
 A\mn\big(\B(\ell_2)\mx\B(\ell_2)\big)
 =A\mx\big(\B(\ell_2)\mx\B(\ell_2)\big).
\end{equation}

We now compare the tensor norms.
By \cite[Remark~4.7 and Theorem~4.8]{PW}, choose a separable unital
nonnuclear $C^*$-subalgebra $\mathcal A\subset\B(\ell_2)$ with the WEP and the LLP.
By the WEP, $\mathcal A\mx D\subseteq\B(\ell_2)\mx D$ isometrically for every
$C^*$-algebra $D$, while the LLP gives $\mathcal A\mx\B(\ell_2)=\mathcal A\mn\B(\ell_2)$
\cite[Theorem~3.3 and Corollary~3.17]{O}.
For $t\in A\odot\mathcal A\odot\B(\ell_2)$ we have
\begin{align*}
 \|t\|_{(A\mn\mathcal A)\mx\B(\ell_2)}
 &\le\|t\|_{A\mx\mathcal A\mx\B(\ell_2)}\\
 &=\|t\|_{A\mx(\B(\ell_2)\mx\B(\ell_2))}\\
 &=\|t\|_{A\mn(\B(\ell_2)\mx\B(\ell_2))}\\
 &=\|t\|_{A\mn(\mathcal A\mx\B(\ell_2))}\\
 &=\|t\|_{A\mn\mathcal A\mn\B(\ell_2)}.
\end{align*}
The inequality follows from the quotient $A\mx\mathcal A\to A\mn\mathcal A$.
The equalities follow successively from the WEP with $D=A\mx\B(\ell_2)$,
\eqref{eq:detectB}, the WEP with $D=\B(\ell_2)$ and injectivity of $\mn$, and the LLP.
Hence, by density,
$(A\mn\mathcal A)\mx\B(\ell_2)=(A\mn\mathcal A)\mn\B(\ell_2)$.
By Kirchberg's criterion \cite[Corollary~3.17]{O}, $A\mn \mathcal A$ has the LLP.
Since $\mathcal A$ is nonnuclear, Theorem~\ref{thm:tensor} forces $A$ to be nuclear.

Since (ii) fails for $A=C^*(\F_\infty)$, Kirchberg's criterion
\cite[Corollary~3.17(iii)]{O} shows that $M\mx N$ fails the WEP,
in particular for $M=N=\B(\ell_2)$.
\end{proof}

\begin{remark}\label{rem:minimal-test}
Under the hypotheses of Theorem~\ref{thm:nuctest} on $M$ and $N$, the minimal
tensor product $M\mn N$ also detects nuclearity. For every $C^*$-algebra $A$,
\[
 A\mn(M\mn N)=A\mx(M\mn N)
 \quad\Longleftrightarrow\quad A\text{ is nuclear}.
\]
Put $D=\B(\ell_2)\mn\B(\ell_2)$. By the two reductions above, now
tensoring the u.c.p.\ retractions minimally, it suffices to show that
the two norms on $A\odot D$ differ whenever $A$ is separable, unital and nonnuclear.

Ozawa \cite[Theorem~1]{OExp} proved that $D$ fails the WEP. By Kirchberg's
criterion \cite[Corollary~3.17(iii)]{O} and density, we can therefore choose
a finite $F\subset\F_\infty$, $\eps>0$ and
\[
 x=\sum_{j=1}^r x_j\otimes b_j\in C^*(\F_\infty)\odot D,\qquad
 x_j\in E_F\odot\B(\ell_2),\quad b_j\in\B(\ell_2),
\]
such that $(1-\eps)\|x\|_{\max}>\|x\|_{\min}$.
Choose $\varphi$ as in the proof of Proposition~\ref{prop:transfer} for $A,F$ and $\eps$.
Then $\varphi(E_F)\subset A\odot\ell_\infty(\{\mathbb M_{m_n}\})$.
Write $\varphi_n$ for its coordinates.
Identifying $\ell_2$ with $\bigoplus_n(\ell_2^{m_n}\otimes\ell_2)$ in the
first factor of $D$, put
\[
 z_j=\big((\varphi_n\otimes\id_{\B(\ell_2)})x_j\big)_n
 \in A\odot\ell_\infty(\{\mathbb M_{m_n}(\B(\ell_2))\})\subset A\odot\B(\ell_2),\qquad
 z=\sum_{j=1}^r z_j\otimes b_j\in A\odot D.
\]
Block compression in that factor gives a u.c.p.\ map
$\Delta:D\to\ell_\infty(\{\mathbb M_{m_n}(D)\})$ with
$(\id_A\otimes\Delta)z=\big((\varphi_n\otimes\id_D)x\big)_n$.
Thus \eqref{eq:transfer} and the block diagonal representation of $z$ give
\[
 \|z\|_{A\mx D}\ge (1-\eps)\|x\|_{\max}
 >\|x\|_{\min}\ge\sup_n\|(\varphi_n\otimes\id_D)x\|_{\min}
 =\|z\|_{A\mn D}.
\]
\end{remark}

\section{A deamplification theorem via quantum expanders}\label{sec:remove}

We now remove the matrix amplification in the factorizations obtained
in Section~\ref{sec:matrix}. We impose no lifting assumption on $A$.

\setcounter{lem}{3}
\begin{thm}\label{cancel}
Let $A,B$ be unital $C^*$-algebras and let $\pi:C^*(\F_\infty)\to B$
be a faithful unital $*$-homomorphism with $B=\B(\ell_2)$ or $B=\pi(C^*(\F_\infty))$.
Suppose there are positive integers $k_n$ and u.c.p.\ maps
$C^*(\F_\infty)\xrightarrow{f_n}\mathbb M_{k_n}(A)\xrightarrow{g_n}B$
such that $g_nf_n\to \pi$ in the point-norm topology. Then there are u.c.p.\ maps
$C^*(\F_\infty)\xrightarrow{\widetilde f_n}A\xrightarrow{\widetilde g_n}B$
such that $\widetilde g_n\widetilde f_n\to \pi$ in the point-norm topology.
\end{thm}
\setcounter{lem}{0}

Let us briefly outline the proof.
To approximate $q$ generators, we start with an approximate factorization through
$\mathbb M_k(A)$ on the first $q+d$ generators. We reserve the last $d$ of these
for a single quantum expander in $\mathbb M_m\otimes\mathbb M_k$. Its degree $d$ is
independent of the matrix size, so we can choose $m$ after fixing $k$.

Given $\eta>0$, we use Lemma~\ref{lem:positive-factorization} to fix $m$ before
choosing the expander. This ensures that every $T$ in the positive unit ball of
$C=\mathbb M_{k^2}(A)$ whose diagonal entries sum to $1_A$ can be written as
$T=(1+\eta)m^{-1}\sum_{j=1}^m v_jv_j^*$ with $v_j$ in the unit ball of $Cp$,
where $p=\epsilon_{11}\otimes1_A$.

Lemma~\ref{rowlemma} turns the spectral gap into an operator inequality for a
normalized Choi matrix $M\in\mathcal C_{mk}(\mathbb M_k(A))$. Writing
$M=[M_{ij}]\in\mathbb M_m(C)$, we find that its rescaled partial trace
$T=m\sum_j M_{jj}$ has precisely these properties.
We encode the prescribed unitaries in the $m$ diagonal blocks, using a different
tensor factor for each block. Lemma~\ref{lem:corner-selection} uses the entries of
$M$ and the factorization of $T$ to select a block from which we can recover
the unitaries, up to a small error, through the corner $pCp\simeq A$.

For an $n$-tuple $(x_1,\ldots,x_n)$, we write $\av_i x_i=n^{-1}\sum_{i=1}^n x_i$.

\subsection{From spectral gap to Choi matrices}
Let $(e_i)_{i=1}^n$ be the standard basis of $\ell_2^n$ and
$\epsilon_{ij}\in\mathbb M_n$ the corresponding matrix units.
We identify $\overline{\ell_2^n}$ with $\ell_2^n$ via $\bar e_i\mapsto e_i$ and
$S_2^n$, the space of Hilbert--Schmidt matrices, with
$\overline{\ell_2^n}\otimes\ell_2^n$ via $\epsilon_{ij}\mapsto\bar e_i\otimes e_j$.
Put
\[
 \Omega_n=\frac1{\sqrt n}\sum_{i=1}^n\bar e_i\otimes e_i
 \in\ell_2^n\otimes\ell_2^n,\qquad
 p_n=\Omega_n\otimes\Omega_n
 =\frac1n\sum_{i,j=1}^n\epsilon_{ij}\otimes\epsilon_{ij}
 \in\mathbb M_n\otimes\mathbb M_n.
\]
Here $\Omega_n\otimes\Omega_n$ denotes the rank-one operator
$\zeta\mapsto\langle\zeta,\Omega_n\rangle\Omega_n$.
Thus $p_n$ is the orthogonal projection onto $\CC 1_n$ in $S_2^n$.
For $U\in\U(\mathbb M_n)$, write $\Ad U(x)=UxU^*$, so that
$\Ad(\bar U)$ corresponds to $\bar U\otimes U$.

Fix $0<\eps<1$. By \cite[Theorem~2.10]{QE} with parameter $1-\eps$, there is an integer $d\ge1$ such that
for each $n\ge2$ we can choose unitaries $U_i\in\mathbb M_n$, $1\le i\le d$, satisfying
\begin{equation}\label{gap}
 \left\|\av_i\Ad U_i-p_n\right\|_{\B(S_2^n)}\le\eps.
\end{equation}
The same estimate holds for $(\bar U_i)$.

For a unital $C^*$-algebra $B$, put
\[
 \mathcal C_n(B)=\left\{M\in\mathbb M_n(B)_+:
 (\mathrm{Tr}_n\otimes\id_B)(M)=\frac1n1_B\right\},
\]
where $\mathrm{Tr}_n=n\tr_n$ is the unnormalized trace. By Choi's criterion,
$\mathcal C_n(B)$ consists precisely of the normalized Choi matrices
\[
 M_\theta=(\id_{\mathbb M_n}\otimes\theta)(p_n)
 =\frac1n\big(\theta(\epsilon_{ij})\big)_{i,j=1}^n
\]
of u.c.p.\ maps $\theta:\mathbb M_n\to B$. In particular, $0\le M\le1$ for every
$M\in\mathcal C_n(B)$.

\begin{lem}\label{rowlemma}
Let $X_1,\ldots,X_d$ belong to the closed unit ball of a unital $C^*$-algebra $B$ and put
$S=\Ree\av_i(\bar U_i\otimes X_i)\in\mathbb M_n(B)$. For every $\kappa>0$ there is
$M\in\mathcal C_n(B)$ such that
\begin{equation}\label{col}
 1-M\le \frac{2}{1-\eps}(1-S)+\kappa\,1.
\end{equation}
\end{lem}
\begin{proof}
We can assume the $X_i$ are unitaries. Indeed, since $\|X_i\|\le1$, each $X_i$ is the $(1,1)$-entry
of a unitary in $\mathbb M_2(B)$. Applying the unitary case in $\mathbb M_2(B)$
and compressing the resulting inequality entrywise to the $(1,1)$-corner gives
\eqref{col}, since this compression maps $\mathcal C_n(\mathbb M_2(B))$ into
$\mathcal C_n(B)$.

Taking the $(1,1)$-corner, we may write the universal representation of
$\mathbb M_n(B)$ as $\id_{\mathbb M_n}\otimes\rho$ on $\overline{\ell_2^n}\otimes K$
for a Hilbert space $K$, where $\rho:B\to\B(K)$ satisfies $\rho(B)''\simeq B^{**}$.
Fix a state $\phi$ of $\mathbb M_n(B)$ and a unit vector
$\xi\in\overline{\ell_2^n}\otimes K$ implementing $\phi$ in this representation.
Put $N=\rho(B)'\subset\B(K)$. Let $\xi_+$ be the unique vector in the natural cone
of $L^2(\mathbb M_n(N))=S_2^n\otimes L^2(N)$ satisfying
\[
 \langle x\xi_+,\xi_+\rangle_{L^2(\mathbb M_n(N))}
 =\langle x\xi,\xi\rangle_{\overline{\ell_2^n}\otimes K}
 \qquad (x\in\mathbb M_n(N)).
\]
Set $\widehat U_i=\bar U_i\otimes\rho(X_i)$ on $\overline{\ell_2^n}\otimes K$. On
$L^2(\mathbb M_n(N))=\overline{\ell_2^n}\otimes \ell_2^n\otimes L^2(N)$, set
$V_i=\Ad(\bar U_i)\otimes1$ and $P=p_n\otimes1$.
By \cite[Theorem~1.6(4)]{Haagerup}, $V_i=a_iJa_iJ$ preserves the natural cone,
where $a_i=\bar U_i\otimes1\in\mathbb M_n(N)$ and $J$ is the modular conjugation.
Since $\rho(X_i)$ commutes with $N$, $V_i\xi_+$ is the natural cone
vector for the state of $\widehat U_i\xi$ on $\mathbb M_n(N)$.
Put $\eta=(1-P)\xi_+$. Since $V_iP=P$ and $\|(\av_i V_i)\eta\|\le\eps\|\eta\|$ by \eqref{gap},
\[
 \begin{aligned}
 2(1-\eps)\|\eta\|^2
 &\le 2\|\eta\|^2-2\Ree\langle(\av_i V_i)\eta,\eta\rangle
 =\av_i\|V_i\xi_+-\xi_+\|^2\\
 &\le 2\av_i\|\widehat U_i\xi-\xi\|^2
 =4\big(1-\Ree\av_i\langle\widehat U_i\xi,\xi\rangle\big)=4\phi(1-S).
 \end{aligned}
\]
The second inequality is the Araki--Yamagami inequality \cite[Theorem~2]{AY} applied to each $i$.

The map $x\xi_+\mapsto x\xi$, $x\in\mathbb M_n(N)$, extends by continuity to an
isometry on the reducing subspace $\overline{\mathbb M_n(N)\xi_+}$.
Extending this isometry by zero on the orthogonal complement, we obtain an
$\mathbb M_n(N)$-intertwiner $W:L^2(\mathbb M_n(N))\to\ell_2^n\otimes K$
which has the form $1_n\otimes D$ for an $N$-intertwiner $D:\ell_2^n\otimes L^2(N)\to K$.
Indeed, since $W$ intertwines the matrix units $\epsilon_{ij}\otimes1$, its off-diagonal
blocks vanish and its diagonal blocks coincide. For $a\in N$, the intertwining relation
for $1_n\otimes a$ reads $D(1_n\otimes a)=aD$. Thus
\[
 \theta_0(x)=D(x\otimes1)D^*+\tr_n(x)(1-DD^*)\qquad(x\in \mathbb M_n)
\]
defines a u.c.p.\ map $\theta_0:\mathbb M_n\to N'\simeq B^{**}$.
In $\mathbb M_n(N')\simeq\mathbb M_n(B^{**})$ its normalized Choi matrix satisfies
\[
 M_{\theta_0}=WPW^*+n^{-2}1_n\otimes(1-DD^*)\ge WPW^*.
\]
Since $W^*\xi=\xi_+$, we obtain
\[
 \phi(1-M_{\theta_0})\le\|(1-P)\xi_+\|^2\le \frac{2}{1-\eps}\phi(1-S).
\]
Here we use the normal extension of $\phi$ to $\mathbb M_n(B^{**})$.

Since $\mathbb M_n$ has the LP, Pisier's theorem
\cite[Theorem~3.6~(i)$\Rightarrow$(iii)]{PL} applied to the class of u.c.p.\ maps
yields a net of u.c.p.\ maps $\theta_\alpha:\mathbb M_n\to B$
converging pointwise weak$^*$ to $\theta_0$.
Entrywise weak$^*$ convergence of the Choi matrices gives
$\phi(M_{\theta_\alpha})\to\phi(M_{\theta_0})$ by normality.

Let $\phi$ range over the weak$^*$ compact state space of $\mathbb M_n(B)$
and $M$ over $\mathcal C_n(B)$ with the norm topology. Put
\[
 f(\phi,M)=\phi\left(1-M-\frac{2}{1-\eps}(1-S)\right).
\]
We have shown that $\inf_M f(\phi,M)\le0$ for every $\phi$.
The function $f$ is separately continuous and affine in each variable.
By Sion's minimax theorem \cite[Corollary~3.3]{Sion}, we have
\[
 \inf_M\sup_\phi f(\phi,M)
 =\sup_\phi\inf_M f(\phi,M)\le0.
\]
Choose $M$ with $\sup_\phi f(\phi,M)<\kappa$.
Since states detect positivity, this gives \eqref{col}.
\end{proof}

\subsection{Positive factorizations through a corner}
\begin{lem}\label{lem:positive-factorization}
For every integer $n\ge1$ and every $\eta>0$ there is an integer $m\ge2$ with the
following property. Let $A$ be a unital $C^*$-algebra. If $X\in\mathbb M_n(A)$
satisfies $0\le X\le1$ and $(\mathrm{Tr}_n\otimes\id_A)(X)=1_A$, then there are
$v_1,\ldots,v_m$ in the closed unit ball of $\mathbb M_{n,1}(A)$ such that
\[
 X=(1+\eta)\av_j v_jv_j^*.
\]
\end{lem}
\begin{proof}
We follow the product argument in the proof of \cite[Theorem~1.2]{NRS}.
If the assertion fails for some $n,\eta$, choose a counterexample
$(A_m,X_m)$ for each $m\ge2$. Put $B=\ell_\infty(\{A_m\}_{m\ge2})$,
$C=\mathbb M_n(B)$ and $p=\epsilon_{11}\otimes1_B$. We identify $Cp$ isometrically
with $\mathbb M_{n,1}(B)$ via the first column, an identification which preserves
products of the form $vw^*$. Then $X=(X_m)_{m\ge2}\in C$ satisfies $0\le X\le1$ and $(\mathrm{Tr}_n\otimes\id_B)(X)=1_B$.

For any lower semicontinuous trace $\tau$ on $C$, possibly unbounded, and
any $Z\in C_+$, we have
\[
 \tau(Z)=\tau\left(\epsilon_{11}\otimes\sum_{i=1}^n Z_{ii}\right).
\]
Indeed, for $w_i=Z^{1/2}(\epsilon_{i1}\otimes1_B)$ we have
$\sum_i w_iw_i^*=Z$ and $\sum_i w_i^*w_i=\epsilon_{11}\otimes\sum_i Z_{ii}$.
Since $X$ and $p$ have the same diagonal sum, so do $1-X$ and $1-p$.
Thus $\tau(X)=\tau(p)$ and $\tau(1-X)=\tau(1-p)$.
For $d_\pm(s)=(\pm s-\gamma)_+$, $\gamma\in\mathbb R$, convexity on $[0,1]$ gives
\[
 \tau(d_\pm(X))
 \le \tau\big(d_\pm(0)(1-X)+d_\pm(1)X\big)
 =\tau(d_\pm(p)).
\]
By \cite[Theorem~1.1]{NRS}, $X$ belongs to the
norm-closed convex hull of the unitary orbit of $p$.

Choose an integer $\ell\ge1$ with $n/\ell\le\eta$. Approximating the weights by
rational numbers and allowing repetitions, we find unitaries $u_1,\ldots,u_s\in C$
such that $Y=s^{-1}\sum_{i=1}^s u_i p u_i^*$ satisfies $\|X-Y\|<1/\ell$.
Since $X\le Y+\ell^{-1}1$, the element $a=X^{1/2}(Y+\ell^{-1}1)^{-1/2}$ has norm
at most one. Identifying $\mathbb M_n$ with $\mathbb M_n\otimes1_B$, we obtain
\[
 X=a(Y+\ell^{-1}1)a^*
 =\frac1s\sum_{i=1}^s(au_i p)(au_i p)^*
  +\frac1\ell\sum_{i=1}^n(a\epsilon_{i1})(a\epsilon_{i1})^*.
\]
Take $\ell$ copies of each $au_i p$ and $s$ copies of each $a\epsilon_{i1}$.
Multiplying each of these $m=s(\ell+n)$ elements by
$\big((1+n/\ell)/(1+\eta)\big)^{1/2}$ gives $v_1,\ldots,v_m$ in the closed unit
ball of $Cp$ with $X=(1+\eta)\av_j v_jv_j^*$.
Evaluation at the $m$-th coordinate contradicts the choice of $(A_m,X_m)$.
\end{proof}

\subsection{Factorization of a diagonal block}
Fix $m\ge2$ and a nonzero Hilbert space $H$. For $y\in\B(H)$, let
$y^{[j]}\in\B(H^{\otimes m})$ act as $y$ on the $j$-th tensor factor and
as the identity on the others. Let $\Sigma_j$ be the set of all u.c.p.\ maps
$\sigma:\B(H^{\otimes m})\to\B(H)$ such that $\sigma(y^{[j]})=y$ for every $y\in\B(H)$.

For a unital $C^*$-algebra $C$, identify $C$ with $1_m\otimes C\subset\mathbb M_m(C)$.
Given a u.c.p.\ map $\Gamma:\mathbb M_m(C)\to\B(H^{\otimes m})$, put
\[
 \Gamma_j(x)=m\Gamma(\epsilon_{jj}\otimes x)
 \qquad(x\in C,\ 1\le j\le m).
\]

\begin{lem}\label{lem:corner-selection}
Let $p$ be a nonzero projection in $C$ and let $M=[M_{ij}]\in\mathbb M_m(C)_+$.
Suppose that, for some $\eta>0$ and $v_1,\ldots,v_m$ in the closed unit ball of $Cp$,
\[
 m\sum_{j=1}^m M_{jj}=(1+\eta)\av_j v_jv_j^*\le1.
\]
Let $\Gamma$ be as above and suppose that each $\Gamma_j$ is unital.
Then for some $j$ there are $\sigma\in\Sigma_j$ and u.c.p.\ maps
$C\xrightarrow{\alpha}pCp\xrightarrow{\beta}\B(H)$ such that
\[
 \|\sigma\Gamma_j-\beta\alpha\|_{\cb}
 \le4\sqrt{4\|\Gamma(1-M)\|+2\eta}.
\]
Moreover, if $B\subseteq\B(H)$ is a unital $C^*$-subalgebra and $\Gamma$ takes
values in $B^{\otimes_{\min}m}$, then $\beta$ can be chosen to take values in $B$.
\end{lem}
\begin{proof}
Put $T=m\sum_{j=1}^m M_{jj}$. Consider the columns of length $m$ over
$\mathbb M_m(C)$ given by
\[
 V_j=(\epsilon_{\ell j}\otimes1_C)_{\ell=1}^m,\qquad
 W_j=(1_m\otimes mM_{j\ell})_{\ell=1}^m.
\]
Positivity of the $2\times2$ principal submatrices of $M$ gives
$M_{\ell j}M_{j\ell}\le\|M_{jj}\|M_{\ell\ell}\le m^{-1}M_{\ell\ell}$,
since $mM_{jj}\le T\le1$. Hence
\[
 W_j^*W_j=m^2\sum_\ell M_{\ell j}M_{j\ell}\le T,\qquad
 \av_j V_j^*V_j=1,\qquad \av_j V_j^*W_j=M.
\]
Put $a_j=v_jv_j^*$ and write $|Z|^2=Z^*Z$ for a column $Z$.
Since $0\le a_j\le1$ and $\av_j a_j=T/(1+\eta)$, we get
\[
 \begin{aligned}
 \av_j|V_j-W_ja_j|^2
 &\le 2\av_j|V_j-W_j|^2+2\av_j(1-a_j)^2\\
 &\le 2(1+T-2M)+2\big(1-T/(1+\eta)\big)\\
 &\le 4(1-M)+2\eta\,1.
 \end{aligned}
\]
Thus the positive operators $z_j=\Gamma(|V_j-W_ja_j|^2)$ satisfy
\[
 \|\av_j z_j\|\le4\|\Gamma(1-M)\|+2\eta.
\]

We claim that $\|\sigma(z_j)\|\le\|\av_i z_i\|$ for some $j$ and $\sigma\in\Sigma_j$.
Each $\Sigma_j$ is convex and compact for pointwise ultraweak convergence
by Banach--Alaoglu, since the defining conditions are closed.
Let $\phi_j$ range over the normal states of $\B(H)$ with the norm topology
and $\sigma_j$ over $\Sigma_j$. Put
\[
 f\big((\phi_j),(\sigma_j)\big)=\av_j\phi_j\big(\sigma_j(z_j)\big).
\]
This function is separately continuous and affine in each variable.
For fixed $(\sigma_j)$ its supremum over $(\phi_j)$ is $\av_j\|\sigma_j(z_j)\|$
by positivity. By Sion's minimax theorem \cite[Corollary~3.3]{Sion},
\[
 \min_{(\sigma_j)}\av_j\|\sigma_j(z_j)\|
 =\min_{(\sigma_j)}\sup_{(\phi_j)}f
 =\sup_{(\phi_j)}\min_{(\sigma_j)}f
 \le\|\av_j z_j\|.
\]
To see the inequality, fix $(\phi_j)$ and take for each $j$ the normal slice
$\sigma_j\in\Sigma_j$ given by
\[
 \sigma_j(b_1\otimes\cdots\otimes b_m)
 =\Big(\prod_{\ell\ne j}\phi_\ell(b_\ell)\Big)b_j
 \qquad(b_1,\ldots,b_m\in\B(H)).
\]
Then $\phi_j\circ\sigma_j=\bigotimes_{\ell=1}^m\phi_\ell$ for every $j$, so
$f=(\bigotimes_\ell\phi_\ell)(\av_j z_j)$. From a minimizing family choose
$\sigma=\sigma_j$ with $\|\sigma(z_j)\|\le\|\av_i z_i\|$.

Set $\Phi=\sigma\Gamma:\mathbb M_m(C)\to\B(H)$ and $R=W_ja_j$.
For $x\in C$, put $D(x)=1_m\otimes1_m\otimes x\in\mathbb M_{m^2}(C)$.
Since $W_j^*D(x)W_j\in 1_m\otimes C$, the formulas
\[
 \alpha_0(x)=v_j^*W_j^*D(x)W_jv_j,\qquad
 \beta_0(b)=\Phi(v_j b v_j^*)\qquad(x\in C,\ b\in pCp)
\]
define completely positive maps $C\xrightarrow{\alpha_0}pCp\xrightarrow{\beta_0}\B(H)$
of norm at most one. Since $V_j^*D(x)V_j=m\epsilon_{jj}\otimes x$ and $a_j=v_jv_j^*$,
\[
 \sigma\Gamma_j(x)=\Phi(V_j^*D(x)V_j),\qquad
 \beta_0\alpha_0(x)=\Phi(R^*D(x)R).
\]
For any two columns $Z,Z'$ of length $m$ over $\mathbb M_m(C)$, matrix Cauchy--Schwarz gives
\[
 \big\|x\mapsto\Phi(Z^*D(x)Z')\big\|_{\cb}
 \le\|\Phi(Z^*Z)\|^{1/2}\|\Phi(Z'^*Z')\|^{1/2}.
\]
Indeed, for $X\in\mathbb M_n(C)$ with $\|X\|\le1$, apply $D$ entrywise to
$\left(\begin{smallmatrix}1&X\\X^*&1\end{smallmatrix}\right)\ge0$.
Multiply on the right by $\operatorname{diag}(1_n\otimes Z,1_n\otimes Z')$
and on the left by its adjoint, then apply $\Phi$ entrywise. The norm of the
off-diagonal block is bounded by the geometric mean of the norms of the diagonal blocks.

Now $\Phi(V_j^*V_j)=\sigma\Gamma_j(1_C)=1$, $\Phi(R^*R)\le1$ and
$\Phi(|V_j-R|^2)=\sigma(z_j)$. Applying the estimate to the two terms in
\[
 V_j^*D(x)V_j-R^*D(x)R=(V_j-R)^*D(x)V_j+R^*D(x)(V_j-R)
\]
gives $\|\sigma\Gamma_j-\beta_0\alpha_0\|_{\cb}\le2\|\sigma(z_j)\|^{1/2}$.

Complete $\alpha_0,\beta_0$ to u.c.p.\ maps $\alpha,\beta$ by adding states
times $p-\alpha_0(1_C)$ and $1-\beta_0(p)$, respectively.
Then $\beta\alpha-\beta_0\alpha_0$ is completely positive, with cb-norm
$\|1-\beta_0\alpha_0(1_C)\|\le2\|\sigma(z_j)\|^{1/2}$. The triangle inequality gives
\[
 \|\sigma\Gamma_j-\beta\alpha\|_{\cb}
 \le4\|\sigma(z_j)\|^{1/2}\le4\sqrt{4\|\Gamma(1-M)\|+2\eta}.
\]

Finally, the $j$-th copy of $\B(H)$ lies in the multiplicative domain of $\sigma$
since $\sigma(y^{[j]})=y$ for all $y\in\B(H)$. Thus $\sigma$ sends its commutant
into $\B(H)'=\CC1$, so for $b_1,\ldots,b_m\in B$,
\[
 \sigma(b_1\otimes\cdots\otimes b_m)
 =\sigma\Big(\prod_{\ell\ne j}b_\ell^{[\ell]}\Big)b_j\in\CC b_j.
\]
By norm density, $\sigma(B^{\otimes_{\min}m})\subseteq B$. Hence if $\Gamma$
takes values in $B^{\otimes_{\min}m}$, then $\beta_0$ takes values in $B$,
and so does $\beta$ since $1-\beta_0(p)\in B$.
\end{proof}

\subsection{Proof of Theorem~\ref{cancel}}
If $B=\pi(C^*(\F_\infty))$, use separability to represent $B$
faithfully and unitally on $\ell_2$. Fix $d,\eps$ as in \eqref{gap} and put $c=2/(1-\eps)$.
Given $q\ge1$ and $\delta>0$, choose u.c.p.\ maps
$C^*(\F_\infty)\xrightarrow{f}\mathbb M_k(A)\xrightarrow{g}B$ with
$\|gf(u_r)-\pi(u_r)\|<\delta$ for $1\le r\le q+d$.

Choose $m$ by Lemma~\ref{lem:positive-factorization} for $k^2$ and $\eta=\delta$.
Put $n=mk$ and $C=\mathbb M_{k^2}(A)$, so that
$\mathbb M_m(C)=\mathbb M_n\otimes\mathbb M_k(A)$.
Choose $U_1,\ldots,U_d\in\mathbb M_n$ as in \eqref{gap}.
By faithfulness of $\pi$ and freeness, there is a unital $*$-homomorphism
$\pi(C^*(\F_\infty))\to\mathbb M_n(\pi(C^*(\F_\infty))^{\otimes_{\min}m})$ sending
\[
 \pi(u_r)\longmapsto\sum_{j=1}^m\epsilon_{jj}\otimes1_k\otimes \pi(u_r)^{[j]},\qquad
 \pi(u_{q+i})\longmapsto U_i\otimes1
 \qquad(1\le r\le q,\ 1\le i\le d)
\]
and the remaining generators to $1$. By Arveson's theorem, extend it to a
u.c.p.\ map $\B(\ell_2)\to\B(\ell_2^n\otimes\ell_2^{\otimes m})$.
Composing with $g$ gives a u.c.p.\ map
$\Theta:\mathbb M_k(A)\to\mathbb M_n(\B(\ell_2^{\otimes m}))$
sending $f(u_r)$ and $f(u_{q+i})$ within $\delta$ of the respective targets.

Viewing $\Omega_n$ as a column vector, define the u.c.p.\ map $\Gamma:\mathbb M_m(C)\to\B(\ell_2^{\otimes m})$ by
\[
 \Gamma(x)=(\Omega_n^*\otimes1)(\id_{\mathbb M_n}\otimes\Theta)(x)(\Omega_n\otimes1)
 \qquad(x\in\mathbb M_m(C)).
\]
Using the product basis indexed by $(j,\ell)$, we obtain for $1\le j\le m$
\[
 \Gamma_j(1_k\otimes x)=\frac1k\sum_{\ell=1}^k
     \Theta(x)_{(j,\ell),(j,\ell)}\qquad(x\in\mathbb M_k(A)).
\]
In particular, for every $j$,
\begin{equation}\label{eq:recover-block}
 \Gamma_j(1_C)=1,\qquad
 \|\Gamma_j(1_k\otimes f(u_r))-\pi(u_r)^{[j]}\|<\delta\qquad(1\le r\le q).
\end{equation}

Since $(\bar U_i\otimes U_i)\Omega_n=\Omega_n$, the estimates for
$\Theta(f(u_{q+i}))$ give
\[
 \Gamma\big(1-\Ree\av_i(\bar U_i\otimes f(u_{q+i}))\big)\le\delta\,1.
\]
By Lemma~\ref{rowlemma} with $X_i=f(u_{q+i})$ and $\kappa=\delta$, there exists
$M\in\mathcal C_n(\mathbb M_k(A))$ such that
\[
 \Gamma(1-M)\le(c+1)\delta\,1.
\]
Write $M=[M_{ij}]\in\mathbb M_m(C)$ and put $T=m\sum_{j=1}^m M_{jj}$. Since
\[
 (\mathrm{Tr}_k\otimes\id_{\mathbb M_k(A)})(T)
 =m(\mathrm{Tr}_n\otimes\id_{\mathbb M_k(A)})(M)
 =\frac1k1_{\mathbb M_k(A)},
\]
we have $T\in\mathcal C_k(\mathbb M_k(A))$. In particular, $0\le T\le1$ and
$(\mathrm{Tr}_{k^2}\otimes\id_A)(T)=1_A$. By the choice of $m$, there are
$v_1,\ldots,v_m$ in the closed unit ball of $Cp\simeq\mathbb M_{k^2,1}(A)$, where
$p=\epsilon_{11}\otimes1_A$ in $C=\mathbb M_{k^2}(A)$, such that
\[
 T=(1+\delta)\av_j v_jv_j^*.
\]

If $B=\pi(C^*(\F_\infty))$, the extension agrees with the original homomorphism
on the range of $g$, so $\Theta$ takes values in $\mathbb M_n(B^{\otimes_{\min}m})$
and $\Gamma$ takes values in $B^{\otimes_{\min}m}$.

Since each $\Gamma_j$ is unital, we can apply Lemma~\ref{lem:corner-selection}
in either case. Taking $H=\ell_2$ and $\eta=\delta$ gives an index
$j$, a map $\sigma\in\Sigma_j$ and u.c.p.\ maps
$C\xrightarrow{\alpha}pCp\xrightarrow{\beta}B$ such that
\[
 \|\sigma\Gamma_j-\beta\alpha\|_{\cb}\le4\sqrt{(4c+6)\delta}.
\]
Identify $pCp$ with $A$ via the $(1,1)$-entry. Define
$\widetilde f:C^*(\F_\infty)\to A$ by $\widetilde f(x)=\alpha(1_k\otimes f(x))$
and put $\widetilde g=\beta:A\to B$. Both maps are u.c.p. Since
$\sigma(\pi(u_r)^{[j]})=\pi(u_r)$, it follows from \eqref{eq:recover-block} that
\[
 \|\widetilde g\widetilde f(u_r)-\pi(u_r)\|
 \le\|\beta\alpha-\sigma\Gamma_j\|_{\cb}+\delta
 \le4\sqrt{(4c+6)\delta}+\delta\qquad(1\le r\le q).
\]
Taking $\delta=1/q$ gives convergence to $\pi$ on the generators as $q\to\infty$,
hence in the point-norm topology by Remark~\ref{rem:generators}.\qed

\section{Local equivalence}\label{sec:end}

\begin{proof}[Proof of Theorems~\ref{thm:Acb} and~\ref{thm:Amb}]
Take $(\pi,\nu)=(j,\cb)$ in Theorem~\ref{thm:Acb}
and $(\pi,\nu)=(\id_{C^*(\F_\infty)},\mb)$ in Theorem~\ref{thm:Amb}.

Assume (i). Taking $r=n$, $\delta=1/n$ and $T_i=\pi(u_i)$ in the proof of
Corollary~\ref{cor:targets} gives unital $*$-homomorphisms
$\varphi_n:C^*(\F_\infty)\to\mathbb M_{k_n}(A)$ and u.c.p.\ maps $\gamma_n$
such that $\gamma_n\varphi_n\to\pi$ on the generators by \eqref{eq:targets},
hence in the point-norm topology by Remark~\ref{rem:generators}.
Theorem~\ref{cancel} now gives (iv).

For (iv)$\Rightarrow$(iii) let $E\subset C^*(\F_\infty)$ be finite-dimensional. Then
\[
 \delta_n=\|(g_nf_n-\pi)|_E\|_\nu
 \leq(\dim E)\|(g_nf_n-\pi)|_E\|\longrightarrow0
\]
by the nuclear norm estimate in \cite[Remark~4.4]{PL}, using an Auerbach basis
of $E$ to bound the nuclear norm of $\id_E$ by $\dim E$. Since $\pi$ is
isometric at all the relevant tensor levels and $f_n,g_n$ are u.c.p.,
$\|f_n|_E\|_\nu\leq1$ and $\|(f_n|_E)^{-1}:f_n(E)\to E\|_\nu\leq(1-\delta_n)^{-1}$
for large $n$. In either case (iii) implies $C^*(\F_\infty)\lemb{\cb}A$, which
excludes exactness by \cite[Theorem~1 and the following remarks]{PE}.
Finally (ii) implies (i) since nuclear algebras are exact.
\end{proof}

\begin{remark}\label{rem:counterexample}
For a counterexample to the converse of implication~\textup{a.}~of Corollary~\ref{cor:local},
let $D$ be a separable unital exact $C^*$-algebra and put $A_D=C^*(\F_\infty)\mn D$.
The embedding $x\mapsto x\otimes1$ has a u.c.p.\ left inverse given by a state slice.

By \cite[Theorem~2.8]{KP}, we have a unital inclusion
$A_D\subset B=C^*(\F_\infty)\mn\mathcal O_2$.
Since $B$ has the LP by Theorem~\ref{thm:tensor}, a unital quotient map from
$C^*(\F_\infty)$ onto $B$ admits a u.c.p.\ section $s$.
Thus $\iota=s|_{A_D}$ is a unital complete isometry and
$A_D\lequiv{\cb}C^*(\F_\infty)$.

By \cite[Remark~3.9]{PW} and Theorem~\ref{thm:tensor},
\[
\begin{aligned}
 A_D\lequiv{\mb}C^*(\F_\infty)
 &\iff A_D\text{ has the LP}\\
 &\iff A_D\text{ has the LLP}\\
 &\iff D\text{ is nuclear}.
\end{aligned}
\]
Suppose now that $D$ is nonnuclear. Then $A_D$ fails the LLP and does not embed
locally in the mb-sense into $C^*(\F_\infty)$. Moreover,
$\|\iota^{-1}\|_{\cb}=1$ but $\|\iota^{-1}\|_{\mb}=\infty$.
Indeed, after maximal tensoring with $C^*(\F_\infty)$, $\iota$ is a $*$-homomorphism
followed by the isometry $\id\otimes s$. Its amplification must therefore have
nonzero kernel, since otherwise it would be isometric, contradicting
\cite[Remark~3.9]{PW}.

If $D$ is also simple, as for $D=C_r^*(\F_2)$, no nonzero quotient $Q$ of $A_D$
has the LLP. Indeed, for the quotient map $r:A_D\twoheadrightarrow Q$,
$d\mapsto r(1\otimes d)$ embeds $D$ unitally into $Q$ by simplicity.
Extend a faithful irreducible representation $\pi:D\to\B(H)$ to a u.c.p.\ map
$\Phi:Q\to\B(H)$ by Arveson's theorem. Since $D$ lies in the multiplicative domain
of $\Phi$, we have $\Phi(r(x\otimes1))\in\pi(D)'=\CC1$.
Thus $\Phi(r(x\otimes d))=\omega(x)\pi(d)$ for some state $\omega$ on $C^*(\F_\infty)$.
Hence $\Phi(Q)=\pi(D)$ by density, so the LLP of $Q$ would pass to $D$, contradicting
Theorem~\ref{thm:exact}.
\end{remark}

\medskip
\noindent \textbf{Acknowledgements.} I am grateful to Gilles Pisier for useful and
stimulating conversations about various questions on WEP and LLP over the past few years.

\medskip
\noindent \textbf{AI Assistance.} A few years ago, after reading Pisier's paper~\cite{PFirst},
we considered proving the dichotomy of Theorem~\ref{thm:Acb} for $C^*$-algebras
with both the WEP and the LLP. A few months ago, we asked ChatGPT for a proof,
without success. More recently, we asked it to try again, this time using the
measure equivalence embedding constructed in~\cite[Proposition~3.4]{RU}.
We then realized that the LLP alone suffices. As for Theorem~\ref{thm:tensor},
we suspected that $A\mx A$ would rarely have the LLP. More precisely,
we conjectured that this could happen only if $A$ were nuclear.
We asked ChatGPT to prove this implication using~\cite{RM}.
We subsequently extended this result to two possibly distinct factors and
arbitrary $C^*$-tensor norms. Finally, we refined and shortened the proofs,
recasting the main arguments in more conceptual terms.

\end{document}